\documentclass[11pt]{article}
\usepackage[letterpaper,margin=1.25in]{geometry}
\usepackage{amsmath,amssymb,amsthm,graphicx,booktabs}
\usepackage{setspace}
\usepackage[round,authoryear]{natbib}
\usepackage[justification=justified,singlelinecheck=false,font=small,labelsep=period]{caption}
\allowdisplaybreaks

\newcommand{\E}{\mathbb{E}}
\newcommand{\Var}{\mathrm{Var}}
\newcommand{\dd}{\,\mathrm{d}}
\newcommand{\ul}[1]{\underline{#1}}
\DeclareMathOperator{\artanh}{artanh}
\DeclareMathOperator{\tr}{tr}
\theoremstyle{plain}
\newtheorem{theorem}{Theorem}
\newtheorem{proposition}[theorem]{Proposition}
\renewcommand{\qedsymbol}{$\blacksquare$}
\begin{document}

\thispagestyle{plain}
\begin{center}
{\Large\bfseries Exact Laws of Yule's Nonsense Correlation for Two and Three Random Walks}\\[2.5em]
{\large Unnikrishna Pillai}\\[1em]
Department of Electrical and Computer Engineering\\
New York University, USA\\[0.5em]
up240@nyu.edu
\end{center}

\newpage

\noindent Running head. Exact laws of nonsense correlation

\medskip
\noindent Address correspondence to Unnikrishna Pillai, Department of Electrical and Computer Engineering, New York University, 370 Jay Street, Brooklyn, NY 11201, USA; e-mail up240@nyu.edu.

\begin{abstract}
\noindent Two independent random walks often show a large sample correlation. This nonsense correlation of Yule underlies spurious regression, and its limit law is the null law of a correlation test on trending series. This paper derives the density of that limit by a reduction that holds for any two independent centered Gaussian paths with a common covariance. Their scatter matrix has a law invariant under rotation, so its shape and orientation separate. The correlation is a fixed function of the eccentricity of the scatter matrix and an independent uniform angle. The law of the eccentricity is an Abel transform of the law of the difference over the sum of two independent quadratic forms. For Wiener paths the two forms are Cram\'er-von Mises variables, and the density of the correlation is an elliptic-integral transform. It vanishes at the ends faster than any power, which no polynomial fit can reproduce. A series of polynomials with rational coefficients and a uniformly convergent cosine form follow. The same law gives the density for walks with correlated increments, and conditioning on a third walk gives the law of the partial correlation, whose tails keep a fixed fraction of the two-walk tails.
\end{abstract}

\noindent\textit{Keywords}. Abel transform, Cram\'er-von Mises distribution, elliptic integrals, Fisher information, Karhunen-Lo\`eve expansion, nonsense correlation, spurious regression, Wiener process.

\newpage

\section{Introduction}

Yule \citeyearpar{yule1926} computed the Pearson correlation of two independent random walks and found it widely dispersed and often large in absolute value, an effect he called nonsense correlation. It is the reason a correlation test applied to two trending series reports dependence that is not there. \citet{phillips1986} placed the effect in the theory of spurious regression. He proved that the coefficient of determination of the regression of one integrated series on an independent one does not vanish as the sample grows. It converges in law to the square of a random limit. Let $W_1(t)$ and $W_2(t)$ be independent Wiener processes on $[0,1]$, let $\bar W_k(t)=W_k(t)-\int_0^1W_k(u)\dd u$ for $k=1,2$, and let
\begin{equation}
\begin{gathered}
Y_{11}=\int_0^1\bar W_1(t)^2\dd t,\qquad Y_{22}=\int_0^1\bar W_2(t)^2\dd t,\qquad Y_{12}=\int_0^1\bar W_1(t)\bar W_2(t)\dd t,\\
\rho=\frac{Y_{12}}{\sqrt{Y_{11}Y_{22}}} .
\end{gathered}
\label{eq:rho}
\end{equation}
By the argument of Phillips the sample correlation of two independent walks converges in law to $\rho$. The correlation $\rho$ does not depend on the scale of either path. By the invariance principle the same limit holds for integrated series with weakly dependent stationary innovations. The law of $\rho$ is the null law of any test of association based on the level correlation of two integrated series, and its tails set the critical values of such a test.

\citet{esw2017} computed the joint transform of the three functionals in (\ref{eq:rho}) in closed form and obtained the variance of $\rho$ as a double integral. \citet{ehv2023} gave the exact second moment for Gaussian walks of finite length and a rate of convergence to the limit. \citet{erz2025} showed that the law of the pair of paths is invariant under rotation and factored the joint transform through the eigenvalues of its parameter matrix. They computed the moments of $\rho$ up to order 16 and approximated the density by Legendre polynomials matched to these moments. \citet{evy2025} built tests of independence for pairs of Gaussian paths from the error of the sampled correlation. The density of $\rho$ itself has remained open. Without it the critical values of the level-correlation test rest on simulation, and the shape of its tails is unknown. A polynomial matched to moments cannot settle the tail question, because the density vanishes at the ends faster than any power.

The idea of this paper is to separate the shape of the scatter matrix from its orientation. The two centered paths trace a curve in the plane, and the three functionals in (\ref{eq:rho}) are the entries of the scatter matrix of that curve. Rotation invariance makes the orientation of the scatter matrix uniform and independent of its shape. The correlation is a fixed function of the orientation and of one shape variable, the eccentricity, so the three-variable problem becomes a one-variable problem. The law of the eccentricity is in turn the Abel transform of the law of the ratio of the difference to the sum of the two integrated squares, which are independent of each other. None of this uses the Wiener covariance. The reduction holds for any two independent centered Gaussian paths with a common covariance, in particular for Gaussian walks of finite length. It extends to walks with correlated increments through a fixed congruence of the scatter matrix. This split is the transferable idea of the paper. It applies to any statistic of the scatter matrix of two such paths, and to the partial correlation given a third path, where only the weights change.

For Wiener paths this paper derives the density of $\rho$ as an elliptic-integral transform of the density of the difference over the sum of two independent Cram\'er-von Mises variables. Near the ends the density vanishes like the exponential of minus a constant over the square root of the distance to the end, with an explicit algebraic prefactor. The density is also an inverse-square-root factor times a convergent series $\sum_nb_nL_n$ of polynomials $L_n$ with rational coefficients. The $b_n$ have an explicit asymptotic form. A cosine series of the ratio density gives a second form that converges uniformly up to the ends.

The even moments of the eccentricity are single integrals of elementary functions and rational combinations of odd zeta values. For walks whose increments have correlation $c$ the density is a single integral against the same law of the eccentricity, and the Fisher information that the limiting correlation carries about $c$ is finite at independence. Polynomial statistics of the correlation give an increasing sequence of lower bounds that converge to that information. The limiting level correlation carries the information about a coupling of the increments that the sample correlation of four to five independent normal pairs carries. For three walks, the partial correlation of two walks given the third is the same problem with the Karhunen-Lo\`eve weights changed by the projection on the complement of the third path. Its density follows from the same formulas, and its end law is that of $\rho$ times a constant $p_3=\pi/3-2/\pi$, about two fifths.

Section~\ref{sec:red} proves the reduction for general weights. Section~\ref{sec:yule} specializes it to Wiener paths and derives the end laws. Section~\ref{sec:ser} gives the series and the cosine form, Section~\ref{sec:mom} the moments, Section~\ref{sec:corr} the law for correlated walks and its Fisher information, and Section~\ref{sec:partial} the partial correlation of three walks. Section~\ref{sec:num} illustrates the three densities, and Section~\ref{sec:disc} discusses what carries over to other paths. Appendix~\ref{app:coef} proves the asymptotic form of the coefficients, Appendix~\ref{app:zeta} the zeta values, and Appendix~\ref{app:partial} the end law of the partial correlation. Walks of finite length, other forms of the ratio density and further derivations are in an extended version \citep{pillai2026}. Throughout, $\E$ denotes expectation, $P$ probability, $\Var$ variance, $\Gamma$ the Gamma function and $j$ the imaginary unit.

\section{The scatter matrix of two Gaussian paths}
\label{sec:red}

This section proves the reduction. The three functionals in (\ref{eq:rho}) are the entries of a two by two scatter matrix whose law is invariant under rotation. The correlation then depends on one shape variable and one uniform angle, and the law of the shape variable is an Abel transform of the law of one ratio. Let $X_1(t)$ and $X_2(t)$ be independent centered Gaussian processes on $[0,1]$ with a common continuous covariance $R(t,u)$. Let $\mu_1\ge\mu_2\ge\dots$ be the positive eigenvalues of $R$, at least two in number, with $\sum_q\mu_q<\infty$ since $R$ is continuous. The Karhunen-Lo\`eve expansion and Parseval's identity give
\begin{equation}
Y_{ik}=\int_0^1X_i(t)X_k(t)\dd t=\sum_{q\ge1}\mu_q\xi_{iq}\xi_{kq},\qquad i,k\in\{1,2\},
\label{eq:Y}
\end{equation}
with all $\xi_{iq}$ independent standard normal. The results of this paper use only the positive summable weights $\mu_q$ in (\ref{eq:Y}), finitely or infinitely many. Let $\ul{\xi}_q=(\xi_{1q},\xi_{2q})^T$. The $2\times2$ scatter matrix is
\begin{equation}
M=\begin{pmatrix}Y_{11}&Y_{12}\\ Y_{12}&Y_{22}\end{pmatrix}=\sum_{q\ge1}\mu_q\,\ul{\xi}_q\ul{\xi}_q^T .
\label{eq:M}
\end{equation}
Let $d_1>d_2$ be its eigenvalues, distinct with probability one, and let $\phi/2\in[0,\pi)$ be the angle of the eigenvector of $d_1$ with the first axis. The eccentricity of $M$ is
\begin{equation}
\kappa=\frac{d_1-d_2}{d_1+d_2},\qquad
\kappa^2=1-\frac{4\det M}{(\tr M)^2},
\label{eq:kappa}
\end{equation}
with $\tr M=d_1+d_2$ the trace and $\det M=d_1d_2$ the determinant. The eccentricity is zero for an isotropic matrix and one for a matrix of rank one, and the correlation $\rho$ is (\ref{eq:rho}).

\begin{theorem}
\label{th:rep}
The angle $\phi$ is uniform on $[0,2\pi)$ and independent of $\kappa$, and
\begin{equation}
\rho=\frac{\kappa\sin\phi}{\sqrt{1-\kappa^2\cos^2\phi}},\qquad
\frac{\rho}{\sqrt{1-\rho^2}}=\frac{\kappa}{\sqrt{1-\kappa^2}}\,\sin\phi .
\label{eq:rep}
\end{equation}
Given $\kappa=x$, the density of $\rho$ and its first two even moments are
\begin{equation}
\begin{gathered}
f_{\rho|\kappa}(r\mid x)=\frac{\sqrt{1-x^2}}{\pi(1-r^2)\sqrt{x^2-r^2}},\qquad |r|<x,\\
\E[\rho^2\mid\kappa]=1-\sqrt{1-\kappa^2},\qquad
\E[\rho^4\mid\kappa]=1-\Big(1+\frac{\kappa^2}{2}\Big)\sqrt{1-\kappa^2}.
\end{gathered}
\label{eq:cond}
\end{equation}
\end{theorem}

\begin{proof}
A fixed rotation of all the $\ul{\xi}_q$ leaves their joint law unchanged and conjugates $M$ by that rotation. It leaves $(d_1,d_2)$ unchanged and shifts $\phi/2$ by its angle modulo $\pi$. The conditional law of $\phi/2$ given $(d_1,d_2)$ is therefore invariant under every shift, hence uniform. The spectral decomposition of $M$ gives
\begin{equation}
Y_{11}=\tfrac12\tr M\,(1+\kappa\cos\phi),\qquad
Y_{22}=\tfrac12\tr M\,(1-\kappa\cos\phi),\qquad
Y_{12}=\tfrac12\tr M\,\kappa\sin\phi ,
\label{eq:Yd}
\end{equation}
and (\ref{eq:rep}) follows with $1-\rho^2=(1-\kappa^2)/(1-\kappa^2\cos^2\phi)$. Given $\kappa=x$, the variable $\tau=\rho/\sqrt{1-\rho^2}$ is a sinusoid of amplitude $a=x/\sqrt{1-x^2}$ with uniform phase, so
\begin{equation*}
f_\tau(\tau)=\frac{1}{\pi\sqrt{a^2-\tau^2}},\quad|\tau|<a;\qquad
\frac{\dd\tau}{\dd\rho}=(1-\rho^2)^{-3/2},
\end{equation*}
which gives the density in (\ref{eq:cond}). The moments follow from $\sin^2\phi=1-\cos^2\phi$ and
\begin{equation*}
\frac{1}{2\pi}\int_0^{2\pi}\frac{\dd\phi}{1-\kappa^2\cos^2\phi}=\frac{1}{\sqrt{1-\kappa^2}}
\end{equation*}
and its derivative in $\kappa^2$.
\end{proof}

The correlation never exceeds the eccentricity in absolute value. With $f_\kappa(x)$ the density of $\kappa$, Theorem~\ref{th:rep} makes the density of $\rho$ an arcsine mixture,
\begin{equation}
f_\rho(r)=\frac{1}{\pi(1-r^2)}\int_{|r|}^{1}\frac{\sqrt{1-x^2}}{\sqrt{x^2-r^2}}\,f_\kappa(x)\dd x .
\label{eq:mix}
\end{equation}

The law of the eccentricity comes from a single ratio. Let
\begin{equation}
\beta=\kappa\cos\phi=\frac{Y_{11}-Y_{22}}{Y_{11}+Y_{22}},
\label{eq:beta}
\end{equation}
and let $h(\beta)$ be its density. The variables $Y_{11}$ and $Y_{22}$ are independent and identically distributed, so $h$ is even. It is the density of a function of the ratio of two independent copies of the quadratic form $\sum_q\mu_q\xi_q^2$. The point $U=(\kappa\cos\phi,\kappa\sin\phi)$ is isotropic in the unit disk, so its density is $p(|u|)$ for a radial profile $p(y)$, and
\begin{equation}
f_\kappa(x)=2\pi x\,p(x),\qquad h(\beta)=2\int_{|\beta|}^1\frac{p(y)\,y\dd y}{\sqrt{y^2-\beta^2}} .
\label{eq:p}
\end{equation}
The elliptic integrals of the first and second kind of modulus $k$,
\begin{equation}
K(k)=\int_0^{\pi/2}\frac{\dd\theta}{\sqrt{1-k^2\sin^2\theta}},\qquad E(k)=\int_0^{\pi/2}\sqrt{1-k^2\sin^2\theta}\,\dd\theta ,
\label{eq:KE}
\end{equation}
satisfy $E(0)=K(0)=\pi/2$ and $\dd E(k)/\dd k=(E(k)-K(k))/k$.

\begin{theorem}
\label{th:dens}
Let the density $h(\beta)$ of $\beta$ be absolutely continuous on $[-1,1]$ with $h(\pm1)=0$. Then
\begin{equation}
f_\kappa(x)=-2x\int_x^1\frac{h'(\beta)}{\sqrt{\beta^2-x^2}}\dd\beta,\qquad
P(\kappa>x)=2\int_0^{\sqrt{1-x^2}}h\big(\sqrt{x^2+v^2}\big)\dd v,
\label{eq:abel}
\end{equation}
and the density of the correlation is
\begin{equation}
f_\rho(r)=\frac{h(|r|)}{\sqrt{1-r^2}}+\frac{2}{\pi\sqrt{1-r^2}}\int_{|r|}^1 h(\beta)\,\frac{\beta\,[E(k)-K(k)]}{\beta^2-r^2}\dd\beta,\qquad k^2=\frac{\beta^2-r^2}{1-r^2}.
\label{eq:frho}
\end{equation}
\end{theorem}

\begin{proof}
The Abel transform in (\ref{eq:p}) has the inverse
\begin{equation*}
p(x)=-\frac1\pi\int_x^1\frac{h'(\beta)\dd\beta}{\sqrt{\beta^2-x^2}},
\end{equation*}
which with $f_\kappa=2\pi xp$ is the first of (\ref{eq:abel}). For the second, insert the transform of (\ref{eq:p}) and exchange the order of integration,
\begin{equation*}
\begin{aligned}
2\int_0^{\sqrt{1-x^2}}h\big(\sqrt{x^2+v^2}\big)\dd v&=4\int_x^1p(y)\,y\int_0^{\sqrt{y^2-x^2}}\frac{\dd v}{\sqrt{y^2-x^2-v^2}}\dd y\\
&=2\pi\int_x^1p(y)\,y\dd y=P(\kappa>x).
\end{aligned}
\end{equation*}
For (\ref{eq:frho}), write $\rho=U_2/\sqrt{1-U_1^2}$ by (\ref{eq:rep}). Differentiating $P(U_2\le r\sqrt{1-U_1^2})$ in $r$ gives
\begin{equation*}
f_\rho(r)=\int_{-1}^1\sqrt{1-v^2}\;p\Big(\sqrt{r^2+(1-r^2)v^2}\Big)\dd v .
\end{equation*}
Insert the inverse transform. Since $\beta^2-r^2-(1-r^2)v^2=(1-r^2)(k^2-v^2)$, the substitution $v=k\sin\theta$ gives
\begin{equation*}
f_\rho(r)=-\frac{1}{\pi\sqrt{1-r^2}}\int_{|r|}^1h'(\beta)\int_{-k}^{k}\frac{\sqrt{1-v^2}\dd v}{\sqrt{k^2-v^2}}\dd\beta
=-\frac{2}{\pi\sqrt{1-r^2}}\int_{|r|}^1h'(\beta)E(k)\dd\beta .
\end{equation*}
Integrate by parts with $h(1)=0$, $E(0)=\pi/2$ at $\beta=|r|$ and
\begin{equation*}
\frac{\dd E(k)}{\dd\beta}=\frac{E(k)-K(k)}{k}\,\frac{\dd k}{\dd\beta}=\frac{\beta\,[E(k)-K(k)]}{\beta^2-r^2}.
\end{equation*}
The integrand of (\ref{eq:frho}) is finite at $\beta=|r|$, where $E(k)-K(k)$ vanishes like $k^2$, and has at most a logarithmic singularity at $\beta=1$.
\end{proof}

Theorem~\ref{th:dens} reduces the density of the correlation to the density $h$ of one ratio, for any common covariance whose $h$ meets its condition. For $\nu\ge3$ equal weights $Y_{11}$ and $Y_{22}$ are multiples of chi-square variables with $\nu$ degrees of freedom, and $(1+\beta)/2$ has the Beta law with both parameters $\nu/2$. Then (\ref{eq:frho}) returns the density $\Gamma(\nu/2)(1-r^2)^{(\nu-3)/2}/(\sqrt\pi\,\Gamma((\nu-1)/2))$ of the sample correlation of $\nu$ independent standard normal pairs without centering. For two independent Gaussian walks of $m$ samples with the sample means removed, the weights are $1/(4\sin^2(q\pi/(2m)))$ for $q=1,\dots,m-1$, and the condition holds for $m\ge4$. For the centered Wiener paths of (\ref{eq:rho}) the weights are those of the next section.

\section{Wiener paths and the end laws}
\label{sec:yule}

The centered Wiener path has the covariance
\begin{equation}
R(t,u)=\min(t,u)-\big(t-\tfrac{t^2}{2}\big)-\big(u-\tfrac{u^2}{2}\big)+\tfrac13 .
\label{eq:R}
\end{equation}
Integrating term by term against $\cos(q\pi u)$, with $q\ge1$ an integer, gives
\begin{equation}
\int_0^1R(t,u)\cos(q\pi u)\dd u=\frac{\cos(q\pi t)}{(q\pi)^2},\qquad \int_0^1R(t,u)\dd u=0,
\label{eq:KL}
\end{equation}
so the eigenfunctions are $\sqrt2\cos(q\pi t)$ and the eigenvalues are $\mu_q=1/(q\pi)^2$. By (\ref{eq:Y}) and the Euler product $\prod_{q=1}^{\infty}(1+a^2/(q\pi)^2)=\sinh a/a$, each of $Y_{11}$ and $Y_{22}$ has the Laplace transform
\begin{equation}
G(z)=\E\big[e^{-zY_{11}}\big]=\Big(\frac{\sqrt{2z}}{\sinh\sqrt{2z}}\Big)^{1/2}
=\sqrt2\,(2z)^{1/4}\sum_{i=0}^{\infty}c_i e^{-\alpha_i\sqrt{2z}},\qquad c_i=\binom{2i}{i}4^{-i},
\label{eq:Gser}
\end{equation}
with $\alpha_i=2i+\frac12$. This is the transform of the Cram\'er-von Mises law. The joint transform of $(Y_{11},Y_{22},Y_{12})$ is the product over $q$ of inverse square roots of $2\times2$ determinants \citep{esw2017}. Inverting (\ref{eq:Gser}) term by term gives the density of $Y_{11}$ as the series of \citet{ad1952},
\begin{equation}
g(u)=\frac{\dd}{\dd u}\Big[\frac{\sqrt2}{\pi\sqrt u}\sum_{i=0}^{\infty}c_i\sqrt{\alpha_i}\,e^{-\alpha_i^2/(4u)}K_{1/4}\Big(\frac{\alpha_i^2}{4u}\Big)\Big],
\label{eq:cvm}
\end{equation}
with $K_{1/4}$ the modified Bessel function of the second kind of order one quarter. The change of variables $Y_{11}=S(1+\beta)/2$, $Y_{22}=S(1-\beta)/2$ gives the density of the ratio (\ref{eq:beta}),
\begin{equation}
h(\beta)=\int_0^\infty g\Big(\frac{S(1+\beta)}{2}\Big)\,g\Big(\frac{S(1-\beta)}{2}\Big)\frac{S}{2}\dd S,\qquad -1<\beta<1.
\label{eq:h}
\end{equation}
For infinitely many positive summable weights, the density of $Y=\sum_q\mu_q\xi_q^2$ is $\E[f_n(y-R_n)]$, with $f_n$ the density of $\sum_{q\le n}\mu_q\xi_q^2$ and $R_n\ge0$ the rest of the sum. For $n\ge4$ the density $f_n$ and its derivative are bounded, vanish for negative argument and are $O(y^{n/2-2})$ at the origin. The density of $Y$ and its derivative are therefore bounded and vanish at the origin to all orders. Differentiating (\ref{eq:h}) under the integral, with this bound near $S=0$ and the exponential decay of the density for large $S$, gives $h$ continuously differentiable on $[-1,1]$ with $h(\pm1)=h'(\pm1)=0$, so Theorem~\ref{th:dens} applies.

The two tails of $g(u)$ fix the tails of $h(\beta)$. At the origin, the first term of (\ref{eq:cvm}) and the large-argument form of $K_{1/4}$ give
\begin{equation}
g(u)=(8\pi)^{-1/2}u^{-2}e^{-1/(8u)}\big[1-\tfrac32u+O(u^2)\big],\qquad u\to0.
\label{eq:glow0}
\end{equation}
At infinity, $G(z)=\pi(z+\pi^2/2)^{-1/2}[1-\tfrac34(z+\pi^2/2)/\pi^2+\cdots]$ at the branch point $z=-\pi^2/2$ gives
\begin{equation}
g(u)=\sqrt{\pi/u}\;e^{-\pi^2u/2}\Big[1+\frac{3}{8\pi^2u}+O(u^{-2})\Big],\qquad u\to\infty.
\label{eq:gup0}
\end{equation}

\begin{theorem}
\label{th:ends}
As $\epsilon\to0$,
\begin{equation}
h(1-\epsilon)=\sqrt{2\pi}\,\epsilon^{-3/2}e^{-\pi/\sqrt{2\epsilon}}\Big[1+\frac{\pi}{4\sqrt2}\sqrt\epsilon+O(\epsilon)\Big],
\label{eq:tail}
\end{equation}
and at the ends of the ranges of the eccentricity and of the correlation
\begin{equation}
\begin{gathered}
P(\kappa>1-\epsilon)\sim2^{7/4}\sqrt\pi\,\epsilon^{-3/4}e^{-\pi/\sqrt{2\epsilon}},\qquad
f_\kappa(1-\epsilon)\sim2^{1/4}\pi^{3/2}\epsilon^{-9/4}e^{-\pi/\sqrt{2\epsilon}},\\
f_\rho(\pm(1-\epsilon))\sim\sqrt\pi\,\epsilon^{-2}e^{-\pi/\sqrt{2\epsilon}}.
\end{gathered}
\label{eq:ends}
\end{equation}
\end{theorem}

\begin{proof}
In (\ref{eq:h}) at $\beta=1-\epsilon$ the first argument of $g$ is large and the second small near the saddle point. The leading forms of (\ref{eq:glow0}) and (\ref{eq:gup0}) turn the integrand into
\begin{equation*}
\frac{1}{\sqrt2\,\epsilon^{2}}\,S^{-3/2}\exp\Big(-\frac{\pi^2S}{2}-\frac{1}{4S\epsilon}\Big),
\qquad
\int_0^\infty S^{-3/2}e^{-aS-b/S}\dd S=\sqrt{\frac\pi b}\,e^{-2\sqrt{ab}},
\end{equation*}
and the identity with $a=\pi^2/2$, $b=1/(4\epsilon)$ gives the leading term of (\ref{eq:tail}) exactly. The mass sits at $S_0=1/(\pi\sqrt{2\epsilon})$, where the first argument is of order $\epsilon^{-1/2}$ and the second of order $\epsilon^{1/2}$, and the parts of the integral where the leading forms fail are exponentially smaller. Appendix~\ref{app:coef} proves the claim of the last sentence with explicit bounds. With $S=S_0v$ and $\Omega=\pi/\sqrt{2\epsilon}$ the next term collects three contributions,
\begin{equation*}
e^{\pi^2S\epsilon/4}\to\frac{\pi\sqrt\epsilon}{4\sqrt2},\qquad
\frac{3}{8\pi^2u}\to\frac{3\sqrt\epsilon}{4\sqrt2\,\pi},\qquad
-\frac{3u}{2}\to-\frac{3\sqrt\epsilon}{4\sqrt2\,\pi},
\end{equation*}
each from $\int_0^\infty v^{-3/2\pm1}e^{-\Omega(v+1/v)/2}\dd v/\int_0^\infty v^{-3/2}e^{-\Omega(v+1/v)/2}\dd v=1+O(1/\Omega)$. The last two cancel, which gives (\ref{eq:tail}).

For the eccentricity, the second form of (\ref{eq:abel}) at $x=1-\epsilon$ has $\sqrt{x^2+v^2}=1-\epsilon+v^2/2+O(\epsilon v^2)$, so by (\ref{eq:tail})
\begin{equation*}
P(\kappa>1-\epsilon)\sim2h(1-\epsilon)\int_0^\infty\exp\Big[-\frac{\pi v^2}{4\epsilon\sqrt{2\epsilon}}\Big]\dd v=2^{5/4}\epsilon^{3/4}h(1-\epsilon).
\end{equation*}
Appendix~\ref{app:coef} shows that the law (\ref{eq:tail}) holds in a sector of complex $\epsilon$ with relative error $O(|\epsilon|^{1/2})$. Cauchy's estimate on the circle of radius $\epsilon^{3/2}$ about $1-\epsilon$ then gives
\begin{equation*}
h'(1-\epsilon)=-\frac{\pi}{2\sqrt2}\,\epsilon^{-3/2}h(1-\epsilon)\big[1+O(\epsilon^{1/2})\big].
\end{equation*}
In the first form of (\ref{eq:abel}) put $\beta=1-\epsilon_1$. Then
\begin{equation*}
\beta^2-x^2\sim2(\epsilon-\epsilon_1),\qquad h(1-\epsilon_1)\sim h(1-\epsilon)\,e^{-\Omega(\epsilon-\epsilon_1)/(2\epsilon)},
\end{equation*}
so
\begin{equation*}
f_\kappa(1-\epsilon)\sim\frac{\pi}{\sqrt2\,\epsilon^{3/2}}\,h(1-\epsilon)\int_0^\infty\frac{e^{-\Omega w/(2\epsilon)}}{\sqrt{2w}}\dd w=2^{-1/4}\pi\,\epsilon^{-3/4}h(1-\epsilon).
\end{equation*}
For the correlation, the first term of (\ref{eq:frho}) at $r=1-\epsilon$ is $h(1-\epsilon)/\sqrt{2\epsilon}$ to leading order. In the integral term $h(\beta)$ decays from $h(r)$ on the scale $\epsilon^{3/2}$. On that scale $[E(k)-K(k)]/(\beta^2-r^2)\to-\pi/(8\epsilon)$, so that part is smaller than the first term by a factor of order $\sqrt\epsilon$. On the range $k^2>\frac12$, $\beta-r$ is of order $\epsilon$ and $h(\beta)$ is smaller than $h(r)$ by a factor $e^{-A/\sqrt\epsilon}$ for a constant $A>0$. The logarithmic singularity of $K(k)$ at $\beta=1$ is integrable.
\end{proof}

\begin{figure}[t]
\centering
\includegraphics[width=0.85\linewidth]{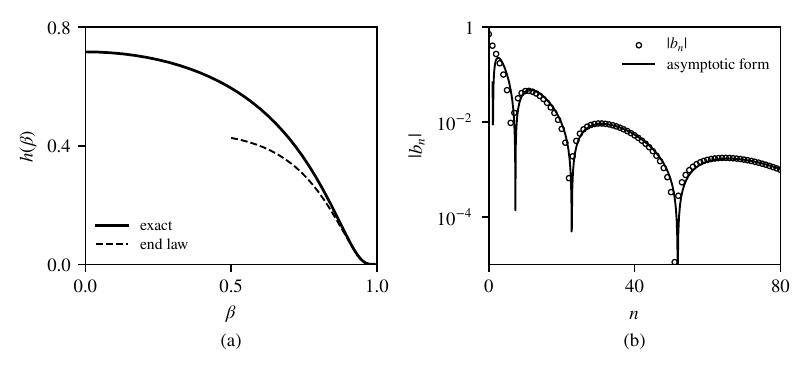}
\caption{(a) Density $h(\beta)$ of the ratio (\ref{eq:beta}) on $0\le\beta<1$, solid from (\ref{eq:h}), dashed the end law (\ref{eq:tail}) with its first correction; the density is even in $\beta$. (b) Coefficients $|b_n|$ of the expansion (\ref{eq:bn}), circles from the contour integral in (\ref{eq:bn}), solid the form (\ref{eq:bnrem}) without its remainder; the dips mark the sign changes.}
\label{fig:tails}
\end{figure}

Fig.~\ref{fig:tails}(a) shows $h(\beta)$ with the end law (\ref{eq:tail}), which lies below the density at $\beta=1/2$ and closes on it beyond $\beta=0.9$. The end law (\ref{eq:ends}) vanishes faster than any power, and no polynomial of fixed degree has this end behavior. By \citet{phillips1986} the coefficient of determination of the regression of one walk on another converges in law to $\rho^2$, whose density is $f_\rho(\sqrt s)/\sqrt s$ for $0<s<1$, so the same end law governs the spurious $R^2$. In the scale of Fisher's transform $z=\artanh\rho$, with $1-\tanh|z|=2e^{-2|z|}[1+O(e^{-2|z|})]$, the end law gives
\begin{equation}
\frac{f_\rho(\tanh z)}{\cosh^2z}\sim\sqrt\pi\,e^{2|z|}\exp\Big(-\frac\pi2e^{|z|}\Big),\qquad |z|\to\infty,
\label{eq:fz}
\end{equation}
so the transformed nonsense correlation has tails that decay like the exponential of an exponential, far thinner than normal tails.

\section{Series for the density}
\label{sec:ser}

The density (\ref{eq:frho}) is a linear map of $h(\beta)$. This section expands $h(\beta)$ in powers of $\beta^2$ and maps the expansion term by term, which gives the density as a series of polynomials with rational coefficients. The ratio density is analytic in the strip $|\mathrm{Re}\,\beta|<1$, and $H(\beta^2)=h(\beta)$ continues analytically to the plane cut along $[1,\infty)$. Appendix~\ref{app:coef} proves both facts. With $0<a<1$ the Taylor coefficients of $H$ are
\begin{equation}
h(\beta)=\sum_{n\ge0}b_n\beta^{2n},\qquad
b_n=\frac{1}{2\pi a^{2n}}\int_0^{2\pi}h(a\,e^{j\theta})e^{-2jn\theta}\dd\theta,\qquad
b_0=2\int_0^\infty u\,g(u)^2\dd u .
\label{eq:bn}
\end{equation}
The singularity of $H$ at one, which Appendix~\ref{app:coef} derives, sets the size of the $b_n$.

\begin{proposition}
\label{pr:rem}
There is a constant $A$ such that for every $n\ge1$
\begin{equation}
b_n=\frac{16}{\pi\sqrt3}\Big(\frac{\pi}{2}\Big)^{1/3}n^{1/6}\exp\Big[-\frac32\Big(\frac{\pi^2n}{4}\Big)^{1/3}\Big]\Big\{\cos\Big[\frac{3\sqrt3}{2}\Big(\frac{\pi}{2}\Big)^{2/3}n^{1/3}-\frac{2\pi}{3}\Big]+\omega(n)\Big\},
\label{eq:bnrem}
\end{equation}
with $|\omega(n)|\le An^{-1/3}$.
In particular $|b_n|\le A'n^{1/6}\exp[-\frac32(\pi^2n/4)^{1/3}]$ for a constant $A'$, and the $b_n$ are absolutely summable.
\end{proposition}

The proof is in Appendix~\ref{app:coef}. Fig.~\ref{fig:tails}(b) shows $|b_n|$ against the form (\ref{eq:bnrem}) for $n$ up to eighty, where the two agree to within the remainder. The cosine changes the sign of $b_n$ in runs of length growing like $n^{2/3}$, and each dip in the figure is one sign change.

\begin{theorem}
\label{th:ser}
Let
\begin{equation}
L_n(x)=\sum_{i=0}^{n}\binom{n}{i}\frac{(x-1)^i}{(2i+1)\,c_i^2},
\label{eq:Ln}
\end{equation}
with $c_i$ of (\ref{eq:Gser}). Each $L_n$ is a polynomial of degree $n$ with rational coefficients, $L_n(1)=1$, $L_0=1$, $L_1(x)=(4x-1)/3$, and for $n\ge2$
\begin{equation*}
(4n^2-1)L_n(x)=4n(n-1+nx)L_{n-1}(x)-4n(n-1)x\,L_{n-2}(x)-1.
\end{equation*}
For $|r|<1$, with the series converging absolutely,
\begin{equation}
f_\rho(r)=\frac{2}{\pi\sqrt{1-r^2}}\sum_{n=0}^{\infty}b_nL_n(r^2).
\label{eq:fseries}
\end{equation}
\end{theorem}

\begin{proof}
Put $x=r^2$ and $\beta^2=x+(1-x)k^2$ in (\ref{eq:frho}). Then
\begin{equation}
\sqrt{1-x}\,f_\rho(r)=\frac2\pi\Big[\frac\pi2\,h(|r|)+\int_0^1h\Big(\sqrt{x+(1-x)k^2}\Big)\,\frac{E(k)-K(k)}{k}\dd k\Big],
\label{eq:Lint}
\end{equation}
a linear map of $h$. Apply it to $(\beta^2-1)^i$ and integrate by parts. The boundary term at $k=0$ cancels $\frac\pi2(x-1)^i$ since $E(0)=\frac\pi2$, and the series of $E$ with Gauss's summation theorem gives
\begin{equation*}
\begin{aligned}
\frac\pi2(x-1)^i+(x-1)^i\int_0^1(1-k^2)^i\frac{E(k)-K(k)}{k}\dd k&=2i(x-1)^i\int_0^1k(1-k^2)^{i-1}E(k)\dd k\\
&=\frac{(x-1)^i}{(2i+1)c_i^2},
\end{aligned}
\end{equation*}
for $i\ge1$, and the case $i=0$ follows from $\int_0^1(E(k)-K(k))\dd k/k=1-\pi/2$. The binomial expansion of $\beta^{2n}=(1+(\beta^2-1))^n$ then maps $\beta^{2n}$ to $(2/\pi)L_n(x)$. The kernel $(E(k)-K(k))/k$ is negative with integral $1-\pi/2$, so the map is bounded in the supremum norm and $|L_n(x)|\le\pi-1$ on $[0,1]$. By Proposition~\ref{pr:rem} the series of $h$ converges absolutely and uniformly on $[0,1]$ and may be mapped term by term. The recurrence follows by comparing the coefficients of $(x-1)^i$, with $c_i/c_{i-1}=(2i-1)/(2i)$.
\end{proof}

The partial sums of (\ref{eq:fseries}) do not converge uniformly up to the ends. Since $L_n(1)=1$, the sum of the first $N$ terms behaves like $2(b_0+\dots+b_{N-1})/(\pi\sqrt{1-r^2})$ as $|r|\to1$. Abel's theorem and $h(1)=0$ make $b_0+\dots+b_{N-1}$ tend to zero, but a partial sum with $b_0+\dots+b_{N-1}\ne0$ is unbounded at the ends. A cosine series of $h$ in the angle $\theta$ with $\beta=\cos(\theta/2)$ removes the defect.

\begin{proposition}
\label{pr:cheb}
Let
\begin{equation}
\eta_n=\frac2\pi\int_0^\pi h\Big(\cos\frac\theta2\Big)\cos n\theta\dd\theta,\qquad
Q_n(x)=\sum_{i=0}^{n}\binom ni\binom{n+i-1}{i}\frac{(x-1)^i}{(2i+1)\,c_i^3}.
\label{eq:cheb}
\end{equation}
The $\eta_n$ decrease faster than any power of $n$, and
\begin{equation}
f_\rho(r)=\frac{2}{\pi\sqrt{1-r^2}}\sum_{n=1}^{\infty}\eta_n\big[Q_n(r^2)-1\big],\qquad |r|<1.
\label{eq:fcheb}
\end{equation}
Each $Q_n(r^2)-1$ carries the factor $1-r^2$. The sum truncated after $n=N$ vanishes at $r=\pm1$ and differs from $f_\rho(r)$ by at most $4(1-1/\pi)\sqrt{1-r^2}\sum_{n>N}n^2|\eta_n|$.
\end{proposition}

\begin{proof}
By Proposition~\ref{pr:rem} the series of $h$ may be differentiated termwise any number of times, so $h$ is smooth on $[-1,1]$, and by (\ref{eq:tail}) and Cauchy's estimates all its derivatives vanish at $\pm1$. The function $h(\cos(\theta/2))$ is therefore smooth and $2\pi$-periodic in $\theta$ and its cosine coefficients decrease faster than any power. Since $\cos n\theta={}_2F_1(-n,n;\tfrac12;1-\beta^2)$,
\begin{equation*}
\cos n\theta=\sum_{i=0}^{n}\binom ni\binom{n+i-1}{i}\frac{(\beta^2-1)^i}{c_i},
\end{equation*}
and the map of the proof of Theorem~\ref{th:ser} sends $\cos n\theta$ to $(2/\pi)Q_n(r^2)$. At $\theta=0$ the cosine series gives $\eta_0/2+\sum_{n\ge1}\eta_n=h(1)=0$, so $h=\sum_{n\ge1}\eta_n(\cos n\theta-1)$, which gives (\ref{eq:fcheb}). For the bound, $|\cos n\theta-1|\le2n^2(1-\beta^2)$, every argument in (\ref{eq:Lint}) has $1-\beta^2\le1-r^2$, and the map has norm $2(1-1/\pi)$.
\end{proof}

\section{Moments}
\label{sec:mom}

\begin{proposition}
\label{pr:mom}
The variance of the correlation is
\begin{equation}
\Var[\rho]=1-\E\Big[\frac{2\sqrt{\det M}}{\tr M}\Big],
\label{eq:varid}
\end{equation}
one minus the mean ratio of the geometric to the arithmetic mean of the eigenvalues of $M$. Every even moment of the eccentricity is a single integral,
\begin{equation}
\E[\kappa^{2i}]=\frac{(i!)^2}{\Gamma(2i)}\int_0^\infty s^{2i-1}\,\frac{\sqrt{2s}}{\sinh\sqrt{2s}}\,[y^i]\prod_{q=1}^{\infty}\Big(1-\frac{16\,y}{((q\pi)^2+2s)^2}\Big)^{-1/2}\dd s,
\label{eq:kmom}
\end{equation}
with $[y^i]$ the coefficient of $y^i$ in the product, and the even moments of the correlation follow by the series
\begin{equation}
\E[\rho^{2i}]=\sum_{n\ge0}\binom{i+n-1}{n}\frac{(2i)!\,(2n)!}{4^{i+n}\,i!\,n!\,(i+n)!}\,\E[\kappa^{2i+2n}],
\label{eq:rhoser}
\end{equation}
whose terms decay faster than any power of $n$.
\end{proposition}

\begin{proof}
By (\ref{eq:cond}) and (\ref{eq:kappa}), $\E[\rho^2]=1-\E[\sqrt{1-\kappa^2}]$ and $\sqrt{1-\kappa^2}=2\sqrt{\det M}/\tr M$. For (\ref{eq:kmom}), pair the coordinates of $\ul{\xi}_q$ into $\varsigma_q=\xi_{1q}+j\xi_{2q}$. Then
\begin{equation*}
V=\sum_{q\ge1}\mu_q\varsigma_q^2=Y_{11}-Y_{22}+2jY_{12},\qquad S=\sum_{q\ge1}\mu_q|\varsigma_q|^2=\tr M,\qquad \kappa=|V|/S .
\end{equation*}
The steps $\mu_q|\varsigma_q|^2$ are independent exponential variables with means $2\mu_q$, and the phases of the $\varsigma_q^2$ are independent and uniform. Averaging $|V|^{2i}=V^i\bar V^i$ over the phases keeps the terms whose two multisets of indices coincide, and $\E\big[(\mu_q|\varsigma_q|^2)^{2n}e^{-s\mu_q|\varsigma_q|^2}\big]=(2n)!\,(2\mu_q)^{2n}(1+2\mu_qs)^{-2n-1}$. With $\sum_n\binom{2n}{n}y^n=(1-4y)^{-1/2}$,
\begin{equation*}
\E\big[|V|^{2i}e^{-sS}\big]=(i!)^2\prod_{q=1}^{\infty}\frac{1}{1+2\mu_qs}\;[y^i]\prod_{q=1}^{\infty}\Big(1-\frac{16y\mu_q^2}{(1+2\mu_qs)^2}\Big)^{-1/2},
\end{equation*}
which for $\mu_q=1/(q\pi)^2$ is $(i!)^2$ times the integrand of (\ref{eq:kmom}) without the factor $s^{2i-1}$. The identity $S^{-2i}=\Gamma(2i)^{-1}\int_0^\infty s^{2i-1}e^{-sS}\dd s$ gives (\ref{eq:kmom}). For (\ref{eq:rhoser}), expand (\ref{eq:rep}) in powers of $\kappa^2\cos^2\phi$ and average $\sin^{2i}\phi\cos^{2n}\phi$ over $\phi$. The terms decay faster than any power because $\E[\kappa^{2n}]=2n\int_0^1x^{2n-1}P(\kappa>x)\dd x$ and $P(\kappa>x)$ obeys (\ref{eq:ends}).
\end{proof}

The second moment is also the double integral of \citet{esw2017}, the case of order two of the moment formula of \citet{erz2025}. The single integral (\ref{eq:kmom}) reduces to zeta values.

\begin{proposition}
\label{pr:zeta}
Let $\lambda(x)=\sum_{n\ge0}(2n+1)^{-x}=(1-2^{-x})\zeta(x)$ be the sum over the odd integers, with $\zeta$ the Riemann zeta function. For every $i\ge1$ the moment $\E[\kappa^{2i}]$ is a rational linear combination of $1,\lambda(3),\lambda(5),\dots,\lambda(2i+1)$. The first three are
\begin{equation}
\begin{gathered}
\E[\kappa^{2}]=\frac52-2\lambda(3),\qquad \E[\kappa^{4}]=\frac{85}{24}-\frac{20}{3}\lambda(3)+\frac{11}{3}\lambda(5),\\
\E[\kappa^{6}]=\frac{703}{160}-\frac{66}{5}\lambda(3)+\frac{45}{2}\lambda(5)-\frac{519}{40}\lambda(7).
\end{gathered}
\label{eq:zetavals}
\end{equation}
\end{proposition}

The proof is in Appendix~\ref{app:zeta}.

\section{Correlated walks and the information in the correlation}
\label{sec:corr}

Let the increments of the two walks have correlation $c$, $|c|<1$. In the limit the pair has the law of $(W_1,cW_1+\sqrt{1-c^2}\,W_0)$ with $W_0$ independent of $W_1$. The coefficient pairs $\ul{\xi}_q$ then have the correlation matrix $C$ with unit diagonal and off-diagonal entries $c$. The scatter matrix has the law of $M_c=C^{1/2}MC^{1/2}$, with $M$ the scatter matrix of independent paths and $C^{1/2}$ the symmetric square root. Any other factor $A$ with $AA^T=C$ is $C^{1/2}$ times an orthogonal matrix, which does not change the law. \citet{erz2025} reduced this case to independent paths by the same linear map and computed its moments. Write $\rho_c$ for the correlation of $M_c$ and $f(r;c)$ for its density.

\begin{theorem}
\label{th:corr}
For $|c|<1$, with $\kappa$ and $\phi$ the eccentricity and angle of $M$,
\begin{equation}
\frac{\rho_c}{\sqrt{1-\rho_c^2}}=\frac{1}{\sqrt{1-c^2}}\Big(\frac{\kappa\sin\phi}{\sqrt{1-\kappa^2}}+\frac{c}{\sqrt{1-\kappa^2}}\Big).
\label{eq:boost}
\end{equation}
With $\tau=r/\sqrt{1-r^2}$, the density of $\rho_c$ is
\begin{equation}
f(r;c)=\frac{\sqrt{1-c^2}}{\pi(1-r^2)^{3/2}}\int_0^1\frac{\sqrt{1-x^2}\,f_\kappa(x)}{\sqrt{x^2-\big(\tau\sqrt{(1-x^2)(1-c^2)}-c\big)^2}}\dd x,
\label{eq:fc}
\end{equation}
the integral running over the values of $x$ at which the expression under the square root is positive. As $c\to0$,
\begin{equation}
f(r;c)=f_\rho(r)-c\,\frac{\dd}{\dd r}\Big[\sqrt{1-r^2}\,h(r)\Big]+O(c^2),\qquad \frac{\dd\E[\rho_c]}{\dd c}\Big|_{c=0}=\E\big[\sqrt{1-\beta^2}\big],
\label{eq:score}
\end{equation}
and the Fisher information $I(c)=\int_{-1}^1(\partial_cf)^2/f\dd r$ that $\rho_c$ carries about $c$ is finite for every $|c|<1$, with
\begin{equation}
I(0)=\int_{-1}^{1}\frac{1}{f_\rho(r)}\Big(\frac{\dd}{\dd r}\Big[\sqrt{1-r^2}\,h(r)\Big]\Big)^2\dd r .
\label{eq:I0}
\end{equation}
\end{theorem}

\begin{proof}
The entries of $M_c$ are
\begin{equation*}
(M_c)_{12}=Y_{12}+\tfrac c2\tr M,\qquad \det M_c=(1-c^2)\det M,\qquad \sqrt{\det M}=\tfrac12\tr M\sqrt{1-\kappa^2},
\end{equation*}
the last by (\ref{eq:Yd}). The ratio $\rho_c/\sqrt{1-\rho_c^2}$ equals $(M_c)_{12}/\sqrt{\det M_c}$, which with (\ref{eq:Yd}) is (\ref{eq:boost}). Given $\kappa=x$, the right side of (\ref{eq:boost}) has the arcsine law of half-width $x/\sqrt{(1-x^2)(1-c^2)}$ centered at $c/\sqrt{(1-x^2)(1-c^2)}$. Its density at $\tau$, times $\dd\tau/\dd r=(1-r^2)^{-3/2}$ and averaged over $f_\kappa$, is (\ref{eq:fc}).

As $c\to0$, (\ref{eq:boost}) gives
\begin{gather*}
\rho_c=\rho+c\,(1-\rho^2)^{3/2}(1-\kappa^2)^{-1/2}+O(c^2),\\
\partial_cf(r;0)=-\partial_r\Big[(1-r^2)^{3/2}\,\E\big[(1-\kappa^2)^{-1/2}\mid\rho=r\big]f_\rho(r)\Big],
\end{gather*}
the second in the weak sense. By (\ref{eq:cond}) and the Abel transform (\ref{eq:p}),
\begin{equation*}
\E\big[(1-\kappa^2)^{-1/2}\mid\rho=r\big]f_\rho(r)=\frac{1}{\pi(1-r^2)}\int_{|r|}^1\frac{f_\kappa(x)\dd x}{\sqrt{x^2-r^2}}=\frac{h(r)}{1-r^2},
\end{equation*}
which gives (\ref{eq:score}). The slope of the mean follows by an integration by parts.

For the smoothness in $c$, put $c=\tanh y$. Then
\begin{equation*}
C^{1/2}=(\cosh y)^{-1/2}\Lambda\Big(\frac y2\Big),\qquad \Lambda(\theta)=\begin{pmatrix}\cosh\theta&\sinh\theta\\ \sinh\theta&\cosh\theta\end{pmatrix},\qquad \Lambda(\theta_1)\Lambda(\theta_2)=\Lambda(\theta_1+\theta_2).
\end{equation*}
The point $U$ of (\ref{eq:p}) does not change when $M$ is scaled, and the congruences form a one-parameter group in $y$, so $U$ moves along the flow of one vector field, which (\ref{eq:Yd}) gives as
\begin{equation}
\frac{\dd U}{\dd y}=\big(-U_1U_2,\;1-U_2^2\big),\qquad \frac{U^T}{|U|}\frac{\dd U}{\dd y}=\frac{U_2(1-|U|^2)}{|U|}.
\label{eq:flow}
\end{equation}
The radial component vanishes on the circle $|U|=1$, and the density of $U$ vanishes there to all orders. The density of $U$ at $c$ is then smooth in $c$, and the weak derivative is the pointwise one. At the ends, (\ref{eq:tail}) and (\ref{eq:ends}) give
\begin{equation*}
\sqrt{1-r^2}\,h(r)\sim2\sqrt\pi\,\epsilon^{-1}e^{-\pi/\sqrt{2\epsilon}},\qquad f_\rho(r)\sim\sqrt\pi\,\epsilon^{-2}e^{-\pi/\sqrt{2\epsilon}},\qquad \epsilon=1-|r|,
\end{equation*}
so the integrand of (\ref{eq:I0}) is a power of $\epsilon^{-1}$ times $e^{-\pi/\sqrt{2\epsilon}}$ and $I(0)$ is finite. The density $f_\rho$ is positive on $(-1,1)$, since $P(\kappa>x)>0$ for every $x<1$.

The matrix $M/(\frac12\tr M)$ has diagonal entries $1\pm U_1$, off-diagonal entry $U_2$ and determinant $1-|U|^2$, so $U$ is a point of the Klein model of the hyperbolic plane. The congruence by $\Lambda(y/2)$ acts on it as the translation by the distance $y=\artanh c$. The law of $U$ at $c$ is the image of its law at $c=0$ under this translation, so the information of $U$ about $y$ is the same for every $c$. The velocity in (\ref{eq:flow}) has divergence $-3U_2$, and with the radial profile $p$ of (\ref{eq:p}) the score of $U$ for $y$ at $c=0$ is
\begin{equation*}
3U_2-\frac{U_2(1-|U|^2)}{|U|}\,\frac{p'(|U|)}{p(|U|)} .
\end{equation*}
As for $f_\kappa$ in the proof of Theorem~\ref{th:ends}, the inverse Abel transform of $h'$ with Cauchy's estimates for $h''$ gives $|p'(x)|\le A(1-x)^{-3/2}p(x)$ for $x$ near one. The law of $M$ has a positive density on the open cone of positive-definite matrices, since $\sum_{q\le3}\mu_q\ul{\xi}_q\ul{\xi}_q^T$ is already the Gram matrix of two independent Gaussian vectors in $\mathbb{R}^3$ with positive densities. The profile $p$ is therefore positive on $[0,1)$, and it is smooth there because $h$ is smooth by the proof of Proposition~\ref{pr:cheb}, so $p'/p$ is bounded on $[0,1-\delta]$ for every $\delta>0$. The score is then $O((1-|U|)^{-1/2})$ near the circle and bounded elsewhere, and its square is integrable against the density of $U$. The correlation $\rho_c$ is a function of $U$, so its information $I(c)(1-c^2)^2$ about $y$ is at most that of $U$, and $I(c)$ is finite for every $c$.
\end{proof}

The increment correlation enters only through (\ref{eq:boost}), so one law of $\kappa$ serves every $c$. The eccentricity of $M_c$ has the same law for $c$ and $-c$, so the eccentricity alone carries no information about $c$ at $c=0$. The information $I(c)$ is that of the limiting statistic $\rho_c$. It need not be the limit of the information of finite walks, because convergence in law does not preserve Fisher information, and \citet{pillai2026} computes the information of walks of finite length.

The information at independence allows a comparison with the sample correlation $\rho_\nu$ of $\nu$ independent standard normal pairs without centering. At independence $\rho_\nu^2$ has the Beta law with parameters one half and $(\nu-1)/2$, so $\E[\rho_\nu^2]=1/\nu$. The density of $\rho_\nu$ follows from the Wishart law of the pairs, and it gives the information $4\Gamma((\nu+1)/2)^4/(\nu\Gamma(\nu/2)^4)$ that $\rho_\nu$ carries about $c$ at $c=0$. Table~\ref{tab:pairs} places the variance of the limiting correlation, the variance of its Fisher transform and its information at independence against the same quantities for four and five pairs. All three put one nonsense correlation between the sample correlations of four and of five independent normal pairs, although by (\ref{eq:fz}) the law of $\rho$ is not a sample-correlation law.

\begin{table}[t]
\centering
\caption{The limiting correlation of two independent walks against the correlation of $\nu$ independent standard normal pairs without centering, at independence. The values for the limiting correlation come from (\ref{eq:rhoser}), (\ref{eq:frho}) and (\ref{eq:I0}).}
\label{tab:pairs}
\begin{tabular}{lccc}\toprule
 & limiting correlation & $\nu=4$ & $\nu=5$\\ \midrule
variance of the correlation & 0.2405 & 0.2500 & 0.2000\\
variance of Fisher's transform & 0.387 & 0.467 & 0.322\\
information at $c=0$ & 3.540 & 3.123 & 4.099\\
\bottomrule\end{tabular}
\end{table}

The integral (\ref{eq:I0}) is not elementary, but polynomial statistics of $\rho_c$ give lower bounds that converge to $I(c)$. At $c=0$ the bounds use only the coefficients $b_n$ and the moments of $\rho$. For $i,k\ge0$ let
\begin{equation}
\delta_i=(2i+1)\,\E\big[\beta^{2i}\sqrt{1-\beta^2}\big]=(2i+1)\sum_{n\ge0}b_n\,\frac{\Gamma(n+i+\frac12)\,\Gamma(\frac32)}{\Gamma(n+i+2)},\qquad \Psi_{ik}=\E[\rho^{2i+2k+2}].
\label{eq:PhiTheta}
\end{equation}
For $N\ge1$ let $\ul\delta=(\delta_0,\dots,\delta_{N-1})^T$ and let $\Psi$ be the $N\times N$ matrix of the $\Psi_{ik}$, $0\le i,k<N$. For $|c|<1$ let $\ul\delta(c)$ be the vector of derivatives in $c$ of $\E[\rho_c],\dots,\E[\rho_c^{2N-1}]$ and $\Psi(c)$ the covariance matrix of $\rho_c,\dots,\rho_c^{2N-1}$, both of size $2N-1$.

\begin{proposition}
\label{pr:Iser}
For $N\ge1$ and $|c|<1$ let $I_N(c)$ be the largest value of the ratio $(\dd\E[s(\rho_c)]/\dd c)^2/\Var[s(\rho_c)]$ over the nonconstant polynomials $s$ of degree at most $2N-1$. Then $\Psi(c)$ is positive definite and
\begin{equation}
I_N(c)=\ul\delta(c)^T\Psi(c)^{-1}\ul\delta(c),\qquad I_1(c)\le I_2(c)\le\cdots\le I(c),\qquad \lim_{N\to\infty}I_N(c)=I(c).
\label{eq:INchain}
\end{equation}
At $c=0$,
\begin{equation}
I_N(0)=\ul\delta^T\Psi^{-1}\ul\delta>0,\qquad I_1(0)=\frac{\big(\E\big[\sqrt{1-\beta^2}\big]\big)^2}{\E[\rho^2]}.
\label{eq:INmom}
\end{equation}
\end{proposition}

\begin{proof}
The score $\partial_c\log f(\rho_c;c)$ has mean zero and second moment $I(c)$. The family is the image of the law at $c=0$ under the smooth translations of the disk, so $f(r;c)$ is smooth in $c$ with $|\partial_cf|$ bounded by $f$ times a square-integrable score. Differentiation under the integral sign gives
\begin{equation*}
\frac{\dd\E[s(\rho_c)]}{\dd c}=\E\big[s(\rho_c)\,\partial_c\log f(\rho_c;c)\big]=\mathrm{Cov}\big[s(\rho_c),\partial_c\log f(\rho_c;c)\big],
\end{equation*}
The ratio in the definition of $I_N(c)$ is the squared length of the projection of the score on the centered $s(\rho_c)$. Its largest value is the squared length of the projection on the span of the centered powers $\rho_c^i$, $1\le i\le2N-1$. That is $\ul\delta(c)^T\Psi(c)^{-1}\ul\delta(c)$, where $\Psi(c)$ is positive definite because $\rho_c$ has a positive density on $(-1,1)$. The spans increase with $N$ and the polynomials are dense in the square-integrable functions of $\rho_c$, which gives (\ref{eq:INchain}). For every $c$, $\rho_c$ has the law of $-\rho_{-c}$, so the means of the even powers are even in $c$. At $c=0$ the even powers are uncorrelated with the odd ones. After the rows and columns of the even powers are removed, $\ul\delta(0)$ and $\Psi(0)$ are $\ul\delta$ and $\Psi$. By (\ref{eq:score}) and an integration by parts,
\begin{equation*}
\frac{\dd\E[\rho_c^{2i+1}]}{\dd c}\Big|_{c=0}=(2i+1)\int_{-1}^1r^{2i}\sqrt{1-r^2}\,h(r)\dd r=\delta_i ,
\end{equation*}
and the series of $h$ with $\int_{-1}^1\beta^{2n+2i}\sqrt{1-\beta^2}\dd\beta=\Gamma(n+i+\frac12)\Gamma(\frac32)/\Gamma(n+i+2)$ gives the second form in (\ref{eq:PhiTheta}). Positivity follows from $\delta_0>0$.
\end{proof}

\section{The partial correlation of three walks}
\label{sec:partial}

Let $W_3$ be a third Wiener process, independent of $W_1$ and $W_2$, with centered path $\bar W_3$ and Karhunen-Lo\`eve coefficients $\xi_{3q}$, and let $Y_{ik}$ be the integrals (\ref{eq:Y}) for $i,k\in\{1,2,3\}$. The partial correlation of the first two walks given the third is
\begin{equation}
\rho_{12\cdot3}=\frac{Y_{12}Y_{33}-Y_{13}Y_{23}}{\sqrt{(Y_{11}Y_{33}-Y_{13}^2)(Y_{22}Y_{33}-Y_{23}^2)}} .
\label{eq:partial}
\end{equation}
It is the correlation of the residuals of the first two centered paths after regression on the third, and the limit of the partial correlation of three long walks. It is computed when a third trending series, such as a market index, may carry all the dependence of the first two. If $W_k=\gamma_kW_3+V_k$ for $k=1,2$, with $V_1$, $V_2$, $W_3$ independent Wiener processes, the residual of the centered $W_k$ on the centered $W_3$ equals that of $V_k$. The law of $\rho_{12\cdot3}$ derived in this section is then the same for all loadings $\gamma_1,\gamma_2$. It is the null law of the hypothesis that the third walk carries all the dependence of the first two.

Let $\ul{u}_k$ be the vector with components $\sqrt{\mu_q}\,\xi_{kq}$, $q\ge1$, so that $Y_{ik}=\ul{u}_i^T\ul{u}_k$. The residuals $\ul{r}_k=\ul{u}_k-(Y_{k3}/Y_{33})\ul{u}_3$, $k=1,2$, have the scatter matrix $M_3$ with entries $\ul{r}_i^T\ul{r}_k$, and $\rho_{12\cdot3}$ is the correlation of $M_3$. Let $\kappa_3$ and $\phi_3$ be the eccentricity and angle of $M_3$, let $h_3(\beta)$ be the density of $\beta_3=[(M_3)_{11}-(M_3)_{22}]/\tr M_3$, and let
\begin{equation}
\begin{gathered}
Y_{33}(s)=\sum_{q\ge1}\frac{\mu_q\xi_{3q}^2}{1+2s\mu_q},\qquad
G_3(s)=G(s)\Big[\frac{Y_{33}(0)}{Y_{33}(s)}\Big]^{1/2},\\
\sigma(a)=\sum_{q\ge1}\frac{1}{(q\pi)^2+a^2}=\frac{a\coth a-1}{2a^2},
\end{gathered}
\label{eq:Y33s}
\end{equation}
with $Y_{33}(0)=Y_{33}$. For $\mathrm{Re}\,s\ge0$ the real part of $Y_{33}(s)$ is $\sum_q\mu_q\xi_{3q}^2(1+2\mu_q\mathrm{Re}\,s)/|1+2s\mu_q|^2>0$, and the principal square root is taken.

\begin{theorem}
\label{th:partial}
Given $\ul{u}_3$, the residuals are independent Gaussian vectors with a common covariance whose nonzero eigenvalues $\mu_{3,q}$ satisfy $\mu_{q+1}\le\mu_{3,q}\le\mu_q$, and
\begin{equation}
\prod_{q=1}^{\infty}(1+2s\mu_{3,q})^{-1/2}=G_3(s),\qquad
\E\big[e^{-s_1(M_3)_{11}-s_2(M_3)_{22}}\mid\ul{u}_3\big]=G_3(s_1)\,G_3(s_2).
\label{eq:cond3}
\end{equation}
The angle $\phi_3$ is uniform and independent of $\kappa_3$, and the representation (\ref{eq:rep}) and the conditional law (\ref{eq:cond}) hold with $\kappa_3,\phi_3,\rho_{12\cdot3}$ in place of $\kappa,\phi,\rho$. The density of $\rho_{12\cdot3}$ is (\ref{eq:frho}) with $h_3$ in place of $h$, where
\begin{equation}
h_3(\beta)=-\frac{2}{\pi(1-\beta)(1-\beta^2)}\int_0^\infty\mathrm{Re}\,\E\Big[G_3'\Big(\frac{jy}{1-\beta}\Big)\overline{G_3\Big(\frac{jy}{1+\beta}\Big)}\Big]\dd y .
\label{eq:h3}
\end{equation}
For $\mathrm{Re}\,s_1,\mathrm{Re}\,s_2\ge0$ and $s_3,s_4>0$ let $z_1,z_2$ be the roots of $z^2-(s_1+s_2+s_3+s_4)z+s_1s_2+s_2s_3+s_1s_4=0$, and let $\sigma_i=\sigma(\sqrt{2z_i})$. Then
\begin{multline}
\E\big[G_3(s_1)G_3(s_2)\big]=\frac1\pi\int_0^\infty\!\!\int_0^\infty\frac{G(z_1)G(z_2)}{\sqrt{s_3s_4}}\Big[\frac{s_1s_2}{6z_1z_2}\\
-\frac{(s_3+s_4)(\sigma_1-\sigma_2)+(z_1z_2-s_1s_2)(\sigma_2/z_2-\sigma_1/z_1)}{z_2-z_1}\Big]\dd s_3\dd s_4,
\label{eq:Phi3}
\end{multline}
with $G(z_1)G(z_2)$ continued analytically to complex $s_1,s_2$.
\end{theorem}

\begin{proof}
Given $\ul{u}_3$, the map $\ul{u}\mapsto\ul{u}-(\ul{u}^T\ul{u}_3/Y_{33})\ul{u}_3$ is the orthogonal projection on the complement of $\ul{u}_3$. The residuals are therefore independent Gaussian vectors whose covariance is the diagonal matrix of the $\mu_q$ compressed to that complement, and Cauchy's interlacing theorem bounds its eigenvalues. Theorem~\ref{th:rep} holds given $\ul{u}_3$, so $\phi_3$ is uniform and independent of $\kappa_3$ and of $\ul{u}_3$. The weights $\mu_{3,q}$ are infinitely many, positive and summable, so by the argument after (\ref{eq:h}) the conditional ratio density $h(\beta\mid\ul{u}_3)$ meets the condition of Theorem~\ref{th:dens}. Each of the two terms of (\ref{eq:frho}) is linear in $h$ with a kernel of one sign, so averaging over $\ul{u}_3$ replaces $h(\beta\mid\ul{u}_3)$ by $h_3$ in both.

With $\mathbf{1}$ the identity and $\mathrm{diag}(\mu)$ the diagonal matrix of the $\mu_q$, the rank-one determinant identity gives
\begin{equation*}
\begin{aligned}
\prod_{q=1}^{\infty}(1+2s\mu_{3,q})&=\det\Big(\mathbf{1}+2s\,\mathrm{diag}(\mu)^{1/2}\Big(\mathbf{1}-\frac{\ul{u}_3\ul{u}_3^T}{Y_{33}}\Big)\mathrm{diag}(\mu)^{1/2}\Big)\\
&=\det\big(\mathbf{1}+2s\,\mathrm{diag}(\mu)\big)\,\frac{\ul{u}_3^T(\mathbf{1}+2s\,\mathrm{diag}(\mu))^{-1}\ul{u}_3}{Y_{33}}
=\frac{G(s)^{-2}\,Y_{33}(s)}{Y_{33}},
\end{aligned}
\end{equation*}
which is (\ref{eq:cond3}). For (\ref{eq:h3}), write $a=(1+\beta)/2$ and $b=(1-\beta)/2$ in the convolution form (\ref{eq:h}) for any positive summable weights, with Laplace transform $G_w(s)$, density $g_w(u)$ and ratio density $h_w(\beta)$, the subscript marking the weights. The Laplace transforms of $Sg_w(bS)$ and $g_w(aS)$ are $-G_w'(s/b)/b^2$ and $G_w(s/a)/a$, and Parseval's identity with $y=2\omega$ gives
\begin{equation*}
\begin{aligned}
h_w(\beta)&=\frac{1}{4\pi ab^2}\int_{-\infty}^{\infty}\Big[-G_w'\Big(\frac{j\omega}{b}\Big)\Big]\overline{G_w\Big(\frac{j\omega}{a}\Big)}\dd\omega\\
&=-\frac{2}{\pi(1-\beta)(1-\beta^2)}\int_0^\infty\mathrm{Re}\Big[G_w'\Big(\frac{jy}{1-\beta}\Big)\overline{G_w\Big(\frac{jy}{1+\beta}\Big)}\Big]\dd y .
\end{aligned}
\end{equation*}
Taking $G_w=G_3$ and averaging over $\ul{u}_3$ under the integral gives (\ref{eq:h3}). The average passes under the integral because interlacing gives $|G_3(jy)|\le|1+2jy\mu_1|^{1/2}|G(jy)|$ and $|G_3'/G_3|\le\sum_q\mu_{3,q}\le\frac16$.

For (\ref{eq:Phi3}), insert $Y_{33}(s)^{-1/2}=\pi^{-1/2}\int_0^\infty s_3^{-1/2}e^{-s_3Y_{33}(s)}\dd s_3$ for both factors and average over the Gaussian $\xi_{3q}$. Fubini's theorem applies because $\mathrm{Re}\,Y_{33}(s)>0$. Since
\begin{equation*}
1+2\mu_q\Big(\frac{s_3}{1+2s_1\mu_q}+\frac{s_4}{1+2s_2\mu_q}\Big)=\frac{(1+2z_1\mu_q)(1+2z_2\mu_q)}{(1+2s_1\mu_q)(1+2s_2\mu_q)},
\end{equation*}
each such factor has positive real part, and the Gaussian average is
\begin{equation*}
\E\big[Y_{33}\,e^{-s_3Y_{33}(s_1)-s_4Y_{33}(s_2)}\big]=\frac{G(z_1)G(z_2)}{G(s_1)G(s_2)}\sum_{q\ge1}\frac{\mu_q(1+2s_1\mu_q)(1+2s_2\mu_q)}{(1+2z_1\mu_q)(1+2z_2\mu_q)} .
\end{equation*}
With $x=(q\pi)^2$ the summand is
\begin{equation*}
\frac1x-\frac{2(s_3+s_4)}{(x+2z_1)(x+2z_2)}-\frac{4(z_1z_2-s_1s_2)}{x(x+2z_1)(x+2z_2)},
\end{equation*}
and $\sum_q1/(q\pi)^2=\frac16$ with $\sum_q1/((q\pi)^2+2z)=\sigma(\sqrt{2z})$ gives the bracket in (\ref{eq:Phi3}). For complex $s_1,s_2$ the factor $G(z_1)G(z_2)$ is $G(s_1)G(s_2)\prod_{q=1}^{\infty}[(1+2s_1\mu_q)(1+2s_2\mu_q)/((1+2z_1\mu_q)(1+2z_2\mu_q))]^{1/2}$ with principal square roots. Since $\overline{G_3(s)}=G_3(\bar s)$, the expectation in (\ref{eq:h3}) is $\partial_{s_1}\E[G_3(s_1)G_3(s_2)]$ at $s_1=jy/(1-\beta)$ and $s_2=-jy/(1+\beta)$, obtained by differentiating (\ref{eq:Phi3}) under the integral sign.
\end{proof}

The variable $\rho_{12\cdot3}$ thus has the same structure as $\rho$, with the conditional weights $\mu_{3,q}$ in place of $\mu_q$. Conditioning on a third path removes one direction, that of the third path, from the space in which each of the first two paths lies, and the interlacing bounds the change in each weight.

\begin{theorem}
\label{th:end3}
Let $p_3=\pi/3-2/\pi=(2/\pi)\sum_{q\ge2}q^{-2}$. As $\epsilon\to0$,
\begin{equation}
h_3(1-\epsilon)\sim p_3\sqrt{2\pi}\,\epsilon^{-3/2}e^{-\pi/\sqrt{2\epsilon}},\qquad
f_{\rho_{12\cdot3}}(\pm(1-\epsilon))\sim p_3\sqrt\pi\,\epsilon^{-2}e^{-\pi/\sqrt{2\epsilon}} .
\label{eq:end3}
\end{equation}
\end{theorem}

The end law of the partial correlation is that of $\rho$ in (\ref{eq:ends}) times $p_3$. Given the third path, the first branch point $-1/(2\mu_{3,1})$ of $G_3$ lies to the left of the first branch point $-1/(2\mu_1)$ of $G$, by an amount proportional to $\xi_{31}^2$ for small $\xi_{31}$. Averaging over $\xi_{31}$ lowers the end law by a factor of order $\epsilon^{1/4}$. The factor $[Y_{33}/Y_{33}(s)]^{1/2}$ in $G_3(s)$ grows like $s^{1/4}$ and restores the order. Together with the change in the strength of the singularity of $G_3$ at its first branch point, these effects average to $(2/\pi)\sum_{q\ge2}\xi_{3q}^2/q^2$, whose mean is $p_3$. By Parseval's identity $\sum_{q\ge2}\xi_{3q}^2/q^2=\pi^2(Y_{33}-\mu_1\xi_{31}^2)$ is the energy of the third path outside its first Karhunen-Lo\`eve mode, the half cosine that carries the trend of a walk. The constant $p_3$ is $2\pi$ times the mean of that energy. Regression on the third path removes from the trend mode of the first two walks only the part of the third walk that lies along it. The rest of the third walk sets the end law. A third walk that was pure trend would leave the partial correlation no ends at all. The two-walk end law (\ref{eq:ends}) carries no such constant, so $p_3$ has no counterpart there. Appendix~\ref{app:partial} gives the proof.

\section{Numerical illustration}
\label{sec:num}

\begin{figure}[t]
\centering
\includegraphics[width=\linewidth]{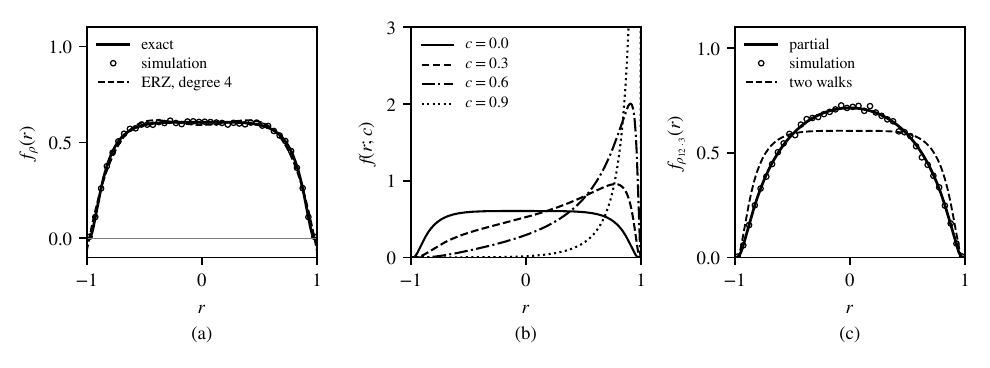}
\caption{(a) Density $f_\rho(r)$ of Yule's nonsense correlation, solid from (\ref{eq:frho}), circles a histogram over simulated pairs of centered Wiener paths, dashed the degree-four fit (\ref{eq:erz4}) of Ernst, Rogers and Zhou (ERZ). (b) Density (\ref{eq:fc}) of the limiting correlation of two walks whose increments have correlation $c=0$, $0.3$, $0.6$ and $0.9$, the last leaving the frame, with a peak of about ten near $r=0.98$ before it vanishes at one. (c) Density of the partial correlation $\rho_{12\cdot3}$ of two walks given a third, solid from (\ref{eq:h3}) and (\ref{eq:Phi3}), circles a histogram over simulated triples of paths, dashed the density of $\rho$.}
\label{fig:density}
\end{figure}

Fig.~\ref{fig:density}(a) shows the density (\ref{eq:frho}) of Yule's correlation against a histogram of $\rho$ over simulated pairs of centered Wiener paths, with the degree-four Legendre fit of \citet{erz2025},
\begin{equation}
f_4(r)=0.59081+0.31001\,r^2-0.97075\,r^4 .
\label{eq:erz4}
\end{equation}
The density is nearly flat over the central half of the range and bends to zero at the ends. The flat part comes from the mixture (\ref{eq:mix}) of U-shaped conditional densities over the broad law of $\kappa$. It puts about two fifths of the probability at $|\rho|$ above one half, which is why the correlation of two independent walks is so often large. The fit (\ref{eq:erz4}) tracks the flat part and turns negative beyond $|r|\approx0.98$, where by (\ref{eq:ends}) the density vanishes faster than any power.

Fig.~\ref{fig:density}(b) shows the density (\ref{eq:fc}) for four values of the increment correlation $c$. The density leans toward $c$ and piles up near one as $c$ grows. At independence the Cram\'er-Rao bound $1/I(0)$, with $I(0)$ from Table~\ref{tab:pairs}, puts the standard deviation of a bounded, locally unbiased estimator of $c$ built from one limiting correlation above one half.

Fig.~\ref{fig:density}(c) shows the density of the partial correlation from Theorem~\ref{th:partial} against a histogram over simulated triples of paths. Partialing out the third walk narrows the law. The density is higher at the center than that of $\rho$, and by (\ref{eq:end3}) its end density approaches $p_3$ times that of $\rho$. The constant $p_3$ appears nowhere in the published theory of nonsense correlation, which treats two walks only and whose end law carries no such constant. A third independent trending series does not remove nonsense correlation, since the partial correlation stays widely dispersed. The histograms in Fig.~\ref{fig:density} use four hundred thousand pairs and two hundred thousand triples of paths built from their Karhunen-Lo\`eve expansions.

\begin{figure}[t]
\centering
\includegraphics[width=0.85\linewidth]{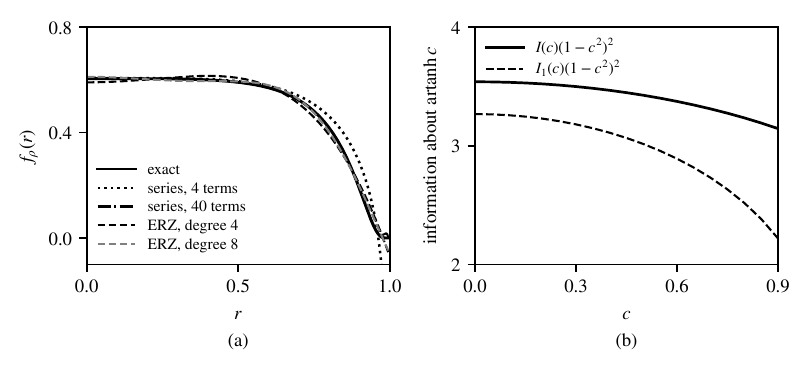}
\caption{(a) Density of Yule's correlation on $0\le r<1$, solid from (\ref{eq:frho}), with the partial sums of the series (\ref{eq:fseries}) of four and forty terms, the fit (\ref{eq:erz4}) of Ernst, Rogers and Zhou, and their fit of degree eight. (b) Fisher information $I(c)(1-c^2)^2$ of the limiting correlation about $\artanh c$, solid, and the bound $I_1(c)(1-c^2)^2$ of (\ref{eq:INchain}), dashed.}
\label{fig:fits}
\end{figure}

Fig.~\ref{fig:fits}(a) shows the partial sums of the series (\ref{eq:fseries}) against the exact density and the Legendre fits. Four terms already give the flat center, forty terms are indistinguishable from the exact density up to $r=0.9$, and both fits turn negative where the density vanishes. Fig.~\ref{fig:fits}(b) shows the Fisher information about $\artanh c$ with the bound $I_1(c)(1-c^2)^2$ of (\ref{eq:INchain}), the information that a linear function of the correlation recovers. The gap between the two curves is what the higher powers of the correlation add, and it widens as $c$ grows.

Table~\ref{tab:crit} lists the two-sided critical values of the two statistics from their densities. Under independence a level correlation of two long walks exceeds $0.832$ in absolute value with probability one in twenty, and a partial correlation given a third walk exceeds $0.795$.

\begin{table}[t]
\centering
\caption{Two-sided critical values of the limiting correlation $|\rho|$ and partial correlation $|\rho_{12\cdot3}|$ of independent walks.}
\label{tab:crit}
\begin{tabular}{lccc}\toprule
level & $0.10$ & $0.05$ & $0.01$\\ \midrule
$|\rho|$ & 0.772 & 0.832 & 0.905\\
$|\rho_{12\cdot3}|$ & 0.724 & 0.795 & 0.885\\
\bottomrule\end{tabular}
\end{table}

\section{Discussion}
\label{sec:disc}

The shape-orientation split of Section~\ref{sec:red} needs only two independent centered Gaussian paths with a common covariance. The covariance enters through the density $h$ of one ratio, and Theorems~\ref{th:rep} and \ref{th:dens}, the series map (\ref{eq:Lint}) and the congruence (\ref{eq:boost}) then hold unchanged. This gives the exact null law of the sample correlation of two independent Gaussian walks of finite length. Its end behavior is a power of the distance to the end, as for normal pairs. The end law (\ref{eq:ends}), the coefficient law (\ref{eq:bnrem}) and the zeta values (\ref{eq:zetavals}) belong to the Wiener weights. For a test of association between two integrated series, the null law of the level correlation has thinner tails than a normal law for Fisher's transform with the variance of Table~\ref{tab:pairs}. The difference is large far out by (\ref{eq:fz}) and starts at about the ten percent point. That normal law overstates the critical values of Table~\ref{tab:crit} at the five and one percent levels, and the critical values stay large. Table~\ref{tab:pairs} says that the limiting level correlation carries the information about a coupling of the increments that the sample correlation of four to five independent normal pairs carries. The differenced series carry information about that coupling that grows with the length of the walks, so the level correlation is a weak statistic for it. For the partial correlation of Section~\ref{sec:partial}, conditioning on a third path only changes the weights. Removing a common linear trend from both walks, as in detrended regressions, also keeps a common covariance, so only $h$ changes. Paths with different covariances, such as two fractional Brownian motions with different indices, lose the rotation invariance, and the reduction does not apply to them.

\section*{Competing interests}

The author declares none.

\section*{Funding}

No specific funding was received for this work.

\appendix
\renewcommand{\theequation}{\Alph{section}.\arabic{equation}}

\section{Analyticity of the ratio density and the coefficient law}
\label{app:coef}
\setcounter{equation}{0}

In this appendix $t_q=q^2\pi^2/2$ and every closed sector lies inside the half plane $\mathrm{Re}\,u>0$. Constants in $O(\cdot)$ depend only on the sector, and $A$ is a positive constant whose value may change from line to line.

\emph{Tails of $g$.} The transform (\ref{eq:Gser}) is analytic off the half line $z\le-t_1$. Closing the inverse Laplace contour to the left gives, for $\mathrm{Re}\,u>0$,
\begin{equation}
\begin{gathered}
g(u)=\int_{t_1}^\infty\Delta(t)e^{-tu}\dd t,\\
\Delta(t)=\frac{(-1)^{i+1}}{\pi}\Big|\frac{\sqrt{2t}}{\sin\sqrt{2t}}\Big|^{1/2}\ \text{on}\ (t_{2i-1},t_{2i}),\qquad \Delta(t)=0\ \text{elsewhere},
\end{gathered}
\label{eq:cut}
\end{equation}
with $\Delta(t)=(t-t_1)^{-1/2}[1+O(t-t_1)]$ near $t_1$. Watson's lemma applied to (\ref{eq:cut}) gives the first line of (\ref{eq:gtails}). The term $i=0$ of (\ref{eq:cvm}) with the Hankel expansion of $K_{1/4}$ gives the second line, since the term $i$ carries the extra factor $e^{-(\alpha_i^2-\alpha_0^2)\mathrm{Re}(1/(2u))}$. In every closed sector
\begin{equation}
\begin{gathered}
g(u)=\sqrt{\pi/u}\,e^{-\pi^2u/2}\big[1+O(|u|^{-1})\big],\qquad |u|\to\infty,\\
g(u)=(8\pi)^{-1/2}u^{-2}e^{-1/(8u)}\big[1+O(|u|)\big],\qquad u\to0,
\end{gathered}
\label{eq:gtails}
\end{equation}
and $g$ is bounded there.

\emph{Analyticity and continuation.} For $\beta$ in the plane cut along $(-\infty,-1]$ and $[1,\infty)$ let $\psi_1=\arg(1+\beta)$, $\psi_2=\arg(1-\beta)$ and $\psi_3=(\psi_1+\psi_2)/2$. Take (\ref{eq:h}) along the ray $\arg S=-\psi_3$,
\begin{equation}
h(\beta)=\int_0^{\infty e^{-j\psi_3}}g\Big(\frac{S(1+\beta)}{2}\Big)\,g\Big(\frac{S(1-\beta)}{2}\Big)\frac{S}{2}\dd S .
\label{eq:hray}
\end{equation}
On the ray
\begin{equation*}
\arg\frac{S(1\pm\beta)}{2}=\pm\frac{\psi_1-\psi_2}{2},\qquad |\psi_1-\psi_2|<\pi ,
\end{equation*}
so for $\beta$ in a compact subset of the cut plane both arguments of $g$ lie in one closed sector. By (\ref{eq:gtails}) the integrand is then $O(e^{-A|S|})$ for large $|S|$ and $O(e^{-A/|S|})$ for small $|S|$, uniformly in $\beta$. For $|\mathrm{Re}\,\beta|<1$ Cauchy's theorem moves the ray back to the positive axis. The integral (\ref{eq:hray}) then continues $h$ analytically to the cut plane, and $H(x)=h(\sqrt x)$ is analytic in the plane cut along $[1,\infty)$. This gives (\ref{eq:bn}).

\emph{Tail law in a sector.} Let $\beta=1-\epsilon$ with $|\arg\epsilon|\le5\pi/6$, and take (\ref{eq:hray}) along the ray $S=S_0v$, $v>0$, with
\begin{equation*}
S_0=\frac{1}{\pi\sqrt{2\epsilon}},\qquad \Omega=\frac{\pi}{\sqrt{2\epsilon}},\qquad \mathrm{Re}\,\Omega\ge|\Omega|\sin\frac{\pi}{12} .
\end{equation*}
Both arguments of $g$ then lie in a closed sector. On $|\epsilon|^{1/2}\le v\le|\epsilon|^{-1/2}$ both forms of (\ref{eq:gtails}) apply, and the integrand in $v$ is
\begin{equation*}
\frac{S_0^{-1/2}}{\sqrt2\,\epsilon^2}\,v^{-3/2}e^{-\Omega(v+1/v)/2}\big[1+O\big(|\epsilon|^{1/2}(v+1/v)\big)\big].
\end{equation*}
With $K_{1/2}$ and $K_{3/2}$ the modified Bessel functions of orders one half and three halves, the leading term and the remainder integrate to
\begin{gather*}
\int_0^\infty\frac{e^{-\Omega(v+1/v)/2}}{v^{3/2}}\dd v=2K_{1/2}(\Omega)=\sqrt{\frac{2\pi}{\Omega}}\,e^{-\Omega},\\
\int_0^\infty\frac{v+1/v}{v^{3/2}}\,e^{-\mathrm{Re}\,\Omega(v+1/v)/2}\dd v=2K_{1/2}(\mathrm{Re}\,\Omega)+2K_{3/2}(\mathrm{Re}\,\Omega).
\end{gather*}
The second integral is bounded by a constant times $|K_{1/2}(\Omega)|$. On $v<|\epsilon|^{1/2}$ and on $v>|\epsilon|^{-1/2}$ one argument of $g$ is of order $|\epsilon|$ or $|\epsilon|^{-1}$, and these ranges are smaller by a factor $e^{-A/|\epsilon|}$. Together,
\begin{equation}
h(1-\epsilon)=\sqrt{2\pi}\,\epsilon^{-3/2}e^{-\pi/\sqrt{2\epsilon}}\big[1+O(|\epsilon|^{1/2})\big],\qquad |\arg\epsilon|\le5\pi/6 .
\label{eq:tailrem}
\end{equation}
With $x=\beta^2$,
\begin{equation*}
\frac{\pi}{\sqrt{2\epsilon}}=\frac{\pi}{(1-x)^{1/2}}-\frac{\pi(1-x)^{1/2}}{8}+O\big(|1-x|^{3/2}\big),
\end{equation*}
and (\ref{eq:tailrem}) becomes, for $|\arg(1-x)|\le2\pi/3+\pi/12$,
\begin{equation}
H(x)=4\sqrt\pi\,(1-x)^{-3/2}e^{-\pi(1-x)^{-1/2}}\big[1+O(|1-x|^{1/2})\big].
\label{eq:Hrem}
\end{equation}

\emph{Proof of Proposition~\ref{pr:rem}.} The coefficient is the Cauchy integral
\begin{equation*}
b_n=\frac{1}{2\pi j}\oint H(x)\,x^{-n-1}\dd x .
\end{equation*}
The contour leaves $x=1$ along the rays $\arg(1-x)=\pm2\pi/3$, on which $|x|^2=1+|1-x|+|1-x|^2$. The arc $|1-x|=1/n$ joins the rays near $x=1$, and an arc $|x|=r_1>1$ closes the contour.

\emph{The scaling.} Let $\Upsilon=(\pi^2n/4)^{1/3}$, and on the two rays let $1-x=(\Upsilon/n)ve^{\pm2\pi j/3}$. The series of $\ln x=\ln(1-(1-x))$ gives, uniformly on $|v-1|\le\frac12$,
\begin{equation}
\begin{gathered}
e^{-\pi(1-x)^{-1/2}}x^{-n-1}=e^{\Upsilon\chi_\pm(v)}\big[1+O(n^{-1/3})\big],\\
\chi_\pm(v)=-2v^{-1/2}e^{\mp\pi j/3}+ve^{\pm2\pi j/3}.
\end{gathered}
\label{eq:phipm}
\end{equation}

\emph{The saddle.} The exponent has a saddle at $v=1$,
\begin{equation*}
\chi_\pm(1)=-\tfrac32\pm j\tfrac{3\sqrt3}{2},\qquad \chi_\pm''(1)=-\tfrac32e^{\mp\pi j/3},\qquad \mathrm{Re}\,\chi_\pm(v)=-v^{-1/2}-\tfrac v2\le-\tfrac32 .
\end{equation*}
On the two rays
\begin{gather*}
\dd x=-\frac{\Upsilon}{n}e^{\pm2\pi j/3}\dd v,\qquad (1-x)^{-3/2}=-\Big(\frac n\Upsilon\Big)^{3/2}v^{-3/2},\\
\int_{1/2}^{3/2}\frac{e^{\Upsilon\chi_\pm(v)}}{v^{3/2}}\dd v=\Big(\frac{4\pi}{3\Upsilon}\Big)^{1/2}e^{\pm\pi j/6}e^{\Upsilon\chi_\pm(1)}\big[1+O(\Upsilon^{-1})\big].
\end{gather*}
With (\ref{eq:Hrem}) and (\ref{eq:phipm}), and with the orientation of the contour, the two rays give complex conjugate contributions with relative error $O(n^{-1/3})$. Their sum is
\begin{equation*}
b_n=\frac{C_n}{\pi}\Big[\cos\Big(\frac{3\sqrt3}{2}\Upsilon-\frac{2\pi}{3}\Big)+O(n^{-1/3})\Big],\qquad C_n=4\sqrt\pi\Big(\frac n\Upsilon\Big)^{1/2}\Big(\frac{4\pi}{3\Upsilon}\Big)^{1/2}e^{-3\Upsilon/2},
\end{equation*}
which is the leading term of (\ref{eq:bnrem}).

\emph{The rest.} Fix $\delta\le1$ so small that (\ref{eq:Hrem}) holds for $|1-x|\le\delta$. For $0\le w\le1$, $\ln(1+w+w^2)\ge w$, so on the rays with $|1-x|\le\delta$
\begin{equation*}
|x|^{-n-1}\le e^{-n|1-x|/2},\qquad \mathrm{Re}\,\chi_\pm(v)\le-\tfrac32-A\min\big(1,(v-1)^2\big),
\end{equation*}
and the integrand is at most a power of $n$ times $\exp[\Upsilon\,\mathrm{Re}\,\chi_\pm(v)]$. Outside $|v-1|\le\frac12$ these parts of the rays contribute a power of $n$ times $e^{-A\Upsilon}$ relative to the leading term. The parts with $|1-x|\ge\delta$ are $O(e^{-An})$ relative to it. On the small arc $\mathrm{Re}(1-x)^{-1/2}\ge\sqrt n/2$, and the arc is $O(e^{-A\sqrt n})$ relative to it. Enlarging the constant to cover finitely many small $n$ gives (\ref{eq:bnrem}). \qedsymbol

\section{Odd zeta values in the moments of the eccentricity}
\label{app:zeta}
\setcounter{equation}{0}

\emph{Proof of Proposition~\ref{pr:zeta}.} Put $a^2=2s$ in (\ref{eq:kmom}). The product in (\ref{eq:kmom}) is $\exp(\frac12\sum_{n\ge1}4^nT_ny^n/n)$, with $\sigma$ of (\ref{eq:Y33s}) and the power sums
\begin{equation}
T_n=\sum_{q\ge1}\Big[\frac{2}{(q\pi)^2+a^2}\Big]^{2n}=-\frac{4^n}{(2n-1)!}\,\frac{\dd^{2n-1}\sigma(a)}{\dd(a^2)^{2n-1}},
\label{eq:sigder}
\end{equation}
so $a^{4i}[y^i]$ of the product is a polynomial in $a$ and $\coth a$ with rational coefficients of degree at most $2i$ in each. Then
\begin{equation}
\begin{gathered}
\E[\kappa^{2i}]=\int_0^\infty F_i(a)\dd a,\\
F_i(a)=\frac{(i!)^2}{\Gamma(2i)\,2^{2i-1}}\;\frac{a^{4i}}{\sinh a}\,[y^i]\prod_{q=1}^{\infty}\Big(1-\frac{16\,y}{((q\pi)^2+a^2)^2}\Big)^{-1/2},
\end{gathered}
\label{eq:Gi}
\end{equation}
where $F_i$ is odd, of order $a^{4i-1}$ at the origin and exponentially small at infinity. For $i=1$,
\begin{equation}
F_1(a)=\frac{a\coth a+a^2/\sinh^2a-2}{\sinh a}.
\label{eq:G1}
\end{equation}

\emph{Expansion in $e^{-a}$.} With $\coth a=(1+e^{-2a})/(1-e^{-2a})$ and $1/\sinh a=2e^{-a}/(1-e^{-2a})$,
\begin{equation}
F_i(a)=\sum_{n\ge0}e^{-(2n+1)a}\sum_{d=0}^{2i}\vartheta_d(2n+1)\,a^d,\qquad a>0,
\label{eq:Qexp}
\end{equation}
with polynomials $\vartheta_d$ of rational coefficients. Over the common denominator $(1-e^{-2a})^{2i+1}$ the coefficient of each $a^d$ in $F_i$ is $e^{-a}$ times a polynomial of degree at most $2i$ in $e^{-2a}$. For $0\le m\le2i$ the coefficient $\binom{n-m+2i}{2i}$ of $e^{-(2n+1)a}$ in $e^{-(2m+1)a}(1-e^{-2a})^{-2i-1}$ is a polynomial in $n$ that vanishes at $n=m-1,\dots,m-2i$. For $i=1$,
\begin{equation}
\vartheta_0(x)=-4,\qquad \vartheta_1(x)=2x,\qquad \vartheta_2(x)=x^2-1.
\label{eq:Q1}
\end{equation}

\emph{Parity.} For $\mathrm{Re}\,a<0$ the same rational function of $e^{-a}$ expands as
\begin{equation*}
F_i(a)=-\sum_{n<0}e^{-(2n+1)a}\sum_{d=0}^{2i}\vartheta_d(2n+1)\,a^d,
\end{equation*}
the same polynomials at the negative odd integers with a change of sign. The oddness of $F_i$ then gives
\begin{equation*}
\sum_{n\ge0}e^{-(2n+1)a}\sum_d\big[\vartheta_d(-2n-1)(-a)^d-\vartheta_d(2n+1)a^d\big]=0,\qquad a>0,
\end{equation*}
and comparing the terms in order of decay as $a\to\infty$ gives
\begin{equation}
\vartheta_d(-x)=(-1)^d\vartheta_d(x).
\label{eq:parity}
\end{equation}

\emph{Mellin regularization.} Let $J_i(z)=\int_0^\infty a^zF_i(a)\dd a$, analytic for $\mathrm{Re}\,z>-1$ with $J_i(0)=\E[\kappa^{2i}]$. The series (\ref{eq:Qexp}) cannot be integrated term by term at $z=0$, since it is not dominated near $a=0$. Write $\vartheta_d(x)=\sum_k\vartheta_{dk}x^k$. For large $\mathrm{Re}\,z$ termwise integration is legitimate and
\begin{equation}
J_i(z)=\sum_{d=0}^{2i}\Gamma(d+1+z)\sum_k\vartheta_{dk}\,\lambda(d+1-k+z),
\label{eq:Jz}
\end{equation}
which continues $J_i$ meromorphically. By (\ref{eq:parity}) only $k\equiv d\pmod2$ occurs, so every argument of $\lambda$ at $z=0$ is odd. The terms with $k=d$ carry the pole $\lambda(1+z)=1/(2z)+O(1)$, whose residue must vanish since $J_i$ is analytic at zero. They leave the rational constant from $\Gamma'(d+1)=d!\,(1+\frac12+\dots+\frac1d+\Gamma'(1))$, with the sum of reciprocals zero for $d=0$. The constant terms of $\lambda(1+z)$ and $\Gamma'(1)$ multiply the vanishing residue sum. The terms with $k\le d-2$ give $\lambda(3),\dots,\lambda(2i+1)$ with rational coefficients. The terms with $k\ge d+2$, if any, are rational, since $\zeta$ is rational at the negative odd integers. Collecting the terms gives
\begin{equation}
\E[\kappa^{2i}]=\frac12\sum_{d=0}^{2i}d!\,\Big(1+\frac12+\dots+\frac1d\Big)\vartheta_{dd}+\sum_{d=0}^{2i}d!\sum_{k\ne d}\vartheta_{dk}\,\lambda(d+1-k).
\label{eq:final}
\end{equation}
For $i=1$, (\ref{eq:Q1}) gives the residue $-4+2+2=0$, the rational part $\frac12[2+3]=\frac52$ and the term $2(-1)\lambda(3)=-2\lambda(3)$, the first value in (\ref{eq:zetavals}). The same steps for $i=2$ and $3$ give the other two values in (\ref{eq:zetavals}). \qedsymbol

\section{Proof of Theorem~\ref{th:end3}}
\label{app:partial}
\setcounter{equation}{0}

In this appendix $A_1,A_2,\dots$ are positive constants, $t_q=q^2\pi^2/2$ as in Appendix~\ref{app:coef}, $t_{3,q}=1/(2\mu_{3,q})$, and $G_3$ is the conditional transform of (\ref{eq:Y33s}) and (\ref{eq:cond3}).

\emph{The conditional cut.} The determinant identity in the proof of Theorem~\ref{th:partial} at $s=-t$ gives
\begin{equation}
\prod_{q=1}^{\infty}(1-2t\mu_{3,q})=\frac{\sin\sqrt{2t}}{\sqrt{2t}}\,\frac{Y_{33}(-t)}{Y_{33}},\qquad Y_{33}(-t)=\sum_{q\ge1}\frac{\xi_{3q}^2}{\pi^2q^2-2t}.
\label{eq:Pt}
\end{equation}
For almost every third path $Y_{33}(-t)$ increases from $-\infty$ to $\infty$ between consecutive $t_q$, so $t_q<t_{3,q}<t_{q+1}$. Let
\begin{equation*}
\Delta_3(t)=\pm\frac1\pi\Big|\prod_{q=1}^{\infty}(1-2t\mu_{3,q})\Big|^{-1/2}\ \text{on}\ (t_{3,2i-1},t_{3,2i}),\qquad \Delta_3(t)=0\ \text{elsewhere},
\end{equation*}
with signs alternating from plus. Closing the inverse Laplace contour to the left, as for (\ref{eq:cut}), gives the conditional density $g_3$ of $(M_3)_{11}$. Inserted for the larger argument in the convolution (\ref{eq:h}) at $\beta=1-\epsilon$, it gives the conditional ratio density,
\begin{equation}
g_3(u)=\int_{t_{3,1}}^\infty\Delta_3(t)e^{-tu}\dd t,\qquad
h(1-\epsilon\mid\ul{u}_3)=-\frac{2}{\epsilon^2}\int_{t_{3,1}}^\infty\Delta_3(t)\,G_3'\Big(\frac{(2-\epsilon)t}{\epsilon}\Big)\dd t ,
\label{eq:h3cut}
\end{equation}
by $\int_0^\infty Se^{-aS}g_3(bS)\dd S=-\partial_a[G_3(a/b)/b]$.

\emph{Two bounds.} By (\ref{eq:Pt}),
\begin{equation*}
|\Delta_3(t)|\le\frac{(2t)^{1/4}}{\pi\,|\sin\sqrt{2t}|^{1/2}}\Big(\frac{Y_{33}}{|Y_{33}(-t)|}\Big)^{1/2}.
\end{equation*}
Let $m$ be the integer part of $\sqrt{2t}/\pi$. The terms $q=m+2,m+3$ of $mY_{33}(-t)$ are $\xi_{3q}^2$ times coefficients in a fixed interval $[1/A_1,A_1]$. The density of their sum is at most $A_1/2$. Given the other coordinates, $\E[|Y_{33}(-t)|^{-3/4}]\le A_2m^{3/4}$. H\"older's inequality with exponents $3$ and $\frac32$ gives
\begin{equation}
\E\big[|\Delta_3(t)|\big]\le A_3\sqrt t\,|\sin\sqrt{2t}|^{-1/2},\qquad t>t_1 .
\label{eq:jump}
\end{equation}
For real $s\ge1$ interlacing gives
\begin{equation*}
G_3(s)\le(1+2s\mu_1)^{1/2}G(s),\qquad \Big|\frac{G_3'(s)}{G_3(s)}\Big|=\sum_{q\ge1}\frac{\mu_{3,q}}{1+2s\mu_{3,q}}\le\frac{A_4}{\sqrt s},
\end{equation*}
so that
\begin{equation}
|G_3'(s)|\le A_5\,s^{1/4}e^{-\sqrt{s/2}},\qquad s\ge1 .
\label{eq:G3bd}
\end{equation}
By (\ref{eq:jump}) and (\ref{eq:G3bd}) both integrals in (\ref{eq:h3cut}) converge absolutely. For the first $n$ weights the contour argument is exact, and dominated convergence under (\ref{eq:jump}) gives the limit $n\to\infty$, since $t_{3,q}$ grows like $q^2$.

\emph{The remainder.} Split the integral in (\ref{eq:h3cut}) at $t_1+a$ with $0<a<t_2-t_1$. By (\ref{eq:jump}) and (\ref{eq:G3bd}) the part beyond $t_1+a$ has mean at most
\begin{equation*}
A_6\,\epsilon^{-9/4}\exp\Big[-\frac{\pi}{\sqrt{2\epsilon}}\Big(1-\frac\epsilon2\Big)^{1/2}\Big(1+\frac{a}{t_1}\Big)^{1/2}\Big],
\end{equation*}
which is smaller than $h(1-\epsilon)$ of (\ref{eq:tail}) by a factor that vanishes faster than any power of $\epsilon$.

\emph{The first mode.} For $t<t_2$ let
\begin{equation*}
\varpi(t)=\sum_{q\ge2}\frac{\xi_{3q}^2}{q^2-t/t_1},\qquad \pi^2Y_{33}=\xi_{31}^2+\varpi(0).
\end{equation*}
Then (\ref{eq:Pt}) factors exactly as
\begin{equation}
\prod_{q=1}^{\infty}(1-2t\mu_{3,q})=\prod_{q=2}^{\infty}\Big(1-\frac{t}{t_q}\Big)\,\frac{\xi_{31}^2+(1-t/t_1)\varpi(t)}{\xi_{31}^2+\varpi(0)} .
\label{eq:fact}
\end{equation}
At $t_1$ the product over $q\ge2$ is $\frac12$ and the numerator of the fraction is $\xi_{31}^2$. The numerator decreases on $[t_1,t_2)$, so
\begin{equation}
t_{3,1}=t_1+\frac{t_1\xi_{31}^2}{\varpi(t_1)}\big[1+O(\xi_{31}^2)\big],\qquad
0\le\Delta_3(t)\le A_7\Big(\frac{\xi_{31}^2+\varpi(0)}{\varpi(t_1)}\Big)^{1/2}(t-t_{3,1})^{-1/2},
\label{eq:locD}
\end{equation}
the bound for $t_{3,1}<t\le t_1+a$.

\emph{Domination.} For $t_{3,1}<t\le t_1+a$ put $s=(2-\epsilon)t/\epsilon$. The bound on $G_3'/G_3$ and (\ref{eq:Y33s}) give
\begin{equation*}
|G_3'(s)|\le\frac{A_4}{\sqrt s}\,G(s)\Big[\frac{Y_{33}}{Y_{33}(s)}\Big]^{1/2},\qquad
\frac{\pi^2Y_{33}(s)}{\sqrt\epsilon}\ge\frac{\sqrt\epsilon}{A_8}\sum_{2\le q\le\epsilon^{-1/2}}\xi_{3q}^2 .
\end{equation*}
The right side of the second bound is $1/A_8$ times a chi-square variable with about $\epsilon^{-1/2}$ degrees of freedom divided by that number. Its negative moments are bounded for small $\epsilon$. The variables $\varpi(0)$ and $\varpi(t_1)$ have positive and negative moments of every order. With (\ref{eq:locD}) these bounds dominate the integrand of (\ref{eq:h3cut}) on $t_{3,1}<t\le t_1+a$ by an integrable function of the third path.

\emph{The local limit.} Put $\xi_{31}=\epsilon^{1/4}x$ and $t=t_{3,1}+\sqrt\epsilon\,y$, so that $t-t_1=O(\sqrt\epsilon)$. Then
\begin{equation*}
\pi^2Y_{33}(s)=\varpi\Big(-\frac{2t_1}{\epsilon}\Big)\big[1+O(\sqrt\epsilon)\big]+O(\xi_{31}^2\epsilon),\qquad
\varpi\Big(-\frac{2t_1}{\epsilon}\Big)=\sum_{q\ge2}\frac{\xi_{3q}^2}{q^2+2/\epsilon},
\end{equation*}
and
\begin{gather*}
\E\Big[\frac{\varpi(-2t_1/\epsilon)}{\sqrt\epsilon}\Big]=\frac{1}{\sqrt\epsilon}\sum_{q\ge2}\frac{1}{q^2+2/\epsilon}\to\frac{\pi}{2\sqrt2},\\
\Var\Big[\frac{\varpi(-2t_1/\epsilon)}{\sqrt\epsilon}\Big]=\frac2\epsilon\sum_{q\ge2}\frac{1}{(q^2+2/\epsilon)^2}=O(\sqrt\epsilon).
\end{gather*}
On this range $Y_{33}'(s)/Y_{33}(s)=O(\epsilon)$ while $G'(s)/G(s)$ is of order $\sqrt\epsilon$, so $G_3'(s)=G'(s)\,[Y_{33}/Y_{33}(s)]^{1/2}[1+O(\sqrt\epsilon)]$. With (\ref{eq:fact}),
\begin{gather*}
\Delta_3(t)=\epsilon^{-1/4}\Big(\frac{\varpi(0)}{\varpi(t_1)}\Big)^{1/2}y^{-1/2}\big(1+o(1)\big),\\
\Big[\frac{Y_{33}}{Y_{33}(s)}\Big]^{1/2}=\epsilon^{-1/4}\Big(\frac{2^{3/2}\varpi(0)}{\pi}\Big)^{1/2}\big(1+o(1)\big),\\
\frac{G'((2-\epsilon)t/\epsilon)}{G'((2-\epsilon)t_1/\epsilon)}\to\exp\Big(-\frac{y}{\sqrt2\,\pi}-\frac{\pi x^2}{2\sqrt2\,\varpi(t_1)}\Big).
\end{gather*}
The two-walk case has the same form with $t_{3,1}=t_1$, jump $(t-t_1)^{-1/2}$ and $x=0$. Dominated convergence in $y$ gives, for the part of (\ref{eq:h3cut}) below $t_1+a$,
\begin{equation*}
\epsilon^{1/4}\,\frac{h(1-\epsilon\mid\ul{u}_3)}{h(1-\epsilon)}\to\varpi(0)\Big(\frac{2^{3/2}}{\pi\,\varpi(t_1)}\Big)^{1/2}\exp\Big(-\frac{\pi x^2}{2\sqrt2\,\varpi(t_1)}\Big).
\end{equation*}

\emph{The average.} The density of $x$ is $\epsilon^{1/4}e^{-\sqrt\epsilon\,x^2/2}/\sqrt{2\pi}$. Averaging over $\xi_{31}$ gives
\begin{equation*}
\frac{\E\big[h(1-\epsilon\mid\ul{u}_3)\mid\xi_{3q},q\ge2\big]}{h(1-\epsilon)}\to\frac{\varpi(0)}{\sqrt{2\pi}}\Big(\frac{2^{3/2}}{\pi\,\varpi(t_1)}\Big)^{1/2}\int_{-\infty}^{\infty}e^{-\pi x^2/(2\sqrt2\,\varpi(t_1))}\dd x=\frac{2\varpi(0)}{\pi},
\end{equation*}
in which $\varpi(t_1)$ cancels. For $t_{3,1}\le t_1+a$,
\begin{equation*}
t_{3,1}-t_1\ge\frac{t_1\xi_{31}^2}{A_9\varpi(t_1)},
\end{equation*}
and by (\ref{eq:G3bd}) this gives the integrand a Gaussian factor in $x$. With the domination of the last paragraph, the limit may be taken under the average. With $\E[\varpi(0)]=\pi^2/6-1$ this gives the first law of (\ref{eq:end3}).

\emph{The correlation.} In (\ref{eq:frho}) with $h_3$ in place of $h$ at $r=1-\epsilon$, the first term is $h_3(r)/\sqrt{2\epsilon}$ to leading order. In the integral term $|E(k)-K(k)|\le A_{10}k^2$ for $k^2\le\frac12$, and $h_3$ decays from $h_3(r)$ on the scale $\epsilon^{3/2}$, so that part is $O(h_3(r))$. On $k^2>\frac12$, $\beta-r$ is of order $\epsilon$ and $h_3$ is smaller than $h_3(r)$ by a factor $e^{-A_{11}/\sqrt\epsilon}$, and the logarithmic singularity of $K(k)$ is integrable. This gives the second law of (\ref{eq:end3}). \qedsymbol

\section*{Acknowledgment}

AI tools were used mainly for editorial assistance including proofreading, literature search and language refinement. All theoretical developments, derivations and conclusions are the author's work.

\end{document}